\documentclass[11pt,a4paper]{amsart}

\usepackage[T1]{fontenc}
\usepackage[utf8]{inputenc}
\usepackage{lmodern}
\usepackage[english]{babel}
\usepackage{amssymb,mathtools}
\usepackage{booktabs,tabularx}
\usepackage{enumitem}
\usepackage[margin=2.8cm]{geometry}
\usepackage{microtype}
\usepackage{xcolor}
\usepackage{palatino}
\usepackage[colorlinks=true,linkcolor=blue!50!black,citecolor=blue!50!black,urlcolor=blue!50!black]{hyperref}

\setlist{itemsep=0.2ex,topsep=0.5ex}
\numberwithin{equation}{section}

\newtheorem{theorem}{Theorem}[section]
\newtheorem{proposition}[theorem]{Proposition}
\newtheorem{lemma}[theorem]{Lemma}
\newtheorem{corollary}[theorem]{Corollary}
\theoremstyle{definition}
\newtheorem{definition}[theorem]{Definition}
\newtheorem{assumption}[theorem]{Assumption}
\newtheorem{example}[theorem]{Example}
\theoremstyle{remark}
\newtheorem{remark}[theorem]{Remark}

\newcommand{\R}{\mathbb{R}}
\newcommand{\one}{\mathbf{1}}
\newcommand{\M}{\mathcal{M}}
\newcommand{\Mp}{\mathcal{M}_{+}}

\newcommand{\diag}{\operatorname{diag}}
\newcommand{\II}{\mathrm{I\!I}}
\newcommand{\la}{\langle}
\newcommand{\ra}{\rangle}
\newcommand{\op}{\mathrm{op}}
\newcommand{\T}{\text{T}}
\newcommand{\Rt}{R_{\mathrm{tan}}}
\newcommand{\Cb}{\bar C}
\newcommand{\sig}{\operatorname{sig}}

\begin{document}

\title[The Fundamental Matrix]{The Fundamental Matrix: Diversification, the Square-Root
Formula, and Manifolds of Constant Risk}

\author{Christiane Scholl}
\address[C.~Scholl]{R+V Versicherung AG, Wiesbaden, Germany}
\email{christiane.scholl@ruv.de}

\author{Joachim Paulusch}
\address[J.~Paulusch]{R+V Lebensversicherung AG, Wiesbaden, Germany}
\email{joachim.paulusch@ruv.de}

\thanks{The views and opinions expressed in this paper are solely those of the authors
and do not necessarily reflect the views or policies of R+V Versicherung AG,
R+V Lebensversicherung AG or any other company of the R+V Group.}

\date{December 6, 2026}


\begin{abstract}
Aggregating risk capital with the square-root formula and a matrix of tail correlations is
standard in insurance regulation and banking, but the formula is exact only in special cases
such as elliptical risks. We describe the diversification structure of a portfolio by its
\emph{manifold of constant risk}, the set of all portfolios that require one unit of capital.
Its shape is governed by a single matrix-valued function of the portfolio mix, which we call
the \emph{fundamental matrix} after the fundamental tensor of Finsler geometry. At the current
portfolio it is the sensitivity-implied tail-correlation matrix of Paulusch and Schlütter: the
unique matrix for which the square-root formula reproduces capital together with all first- and
second-order sensitivities. Through the fundamental matrix, geometric notions acquire economic
meaning: the normal of the manifold is the vector of marginal capital rates, its tangent vectors
are capital-neutral reallocations, and its curvature is the second-order capital cost of such
reallocations. Factorising the fundamental matrix yields a small set of deterministic stress
scenarios, as used in stress testing, whose losses reproduce capital and its sensitivities; 
the first is the Euler
allocation, the others describe how diversification changes, which links the analysis to
scenario-based extensions of the Solvency~II standard formula. A risk function never penalises
diversification exactly when its fundamental matrix is positive semi-definite everywhere, and
without hedges no unit-capital portfolio holds more than one unit of stand-alone capital in any
line. In elliptical models the fundamental matrix is the correlation matrix, whatever the risk
measure. How fast it changes with the portfolio mix measures the departure from ellipticity; this
yields error bounds for the square-root formula and a third-order correction. Finally, the
fundamental matrix characterises the RORAC-optimal portfolio. The sensitivity of the optimum to
estimation errors, in expected returns and in the fundamental matrix itself, is governed by the
curvature of the manifold of constant risk. Markowitz optimisation with a recalibrated
fundamental matrix converges quadratically to the true optimum, and the return forgone by
steering with a mis-calibrated correlation matrix depends only on the error in the marginal
capital rates it implies. 
\end{abstract}

\maketitle

\section{Introduction}\label{sec:intro}

Correlation-based risk aggregation computes the aggregate risk of a portfolio as
$\sqrt{x^\T R\,x}$ from a vector $x$ of stand-alone risk measurements and a matrix $R$ of
``tail correlations''. This \emph{square-root formula} underlies the Solvency~II standard
formula, the US Risk-Based Capital framework, C-ROSS, the Insurance Capital Standard and the
variance--covariance approach in banking. Its suitability has been debated for a long time:
the formula imitates the aggregation of normally distributed risks and may be unstable
\cite{PfSt}, its interplay with multi-level aggregation is delicate \cite{Fi}, and
diversification benefits depend strongly on how dependence in the tail is modelled \cite{BDI}.
Paulusch \cite{Pa17} proposed to read the formula not as a variance--covariance computation
but as an aggregation rule in its own right: it defines a norm and hence a homogeneous,
subadditive and, for non-negative correlation parameters, monotone way of aggregating risk,
a \emph{diversification function}, to which Euler's allocation principle applies. Paulusch
and Schlütter \cite{PS} then showed that the traditional calibration of $R$, with ones on the
diagonal and off-diagonal entries chosen to reproduce the aggregate risk of benchmark
portfolios \cite{CKK,Mi}, can severely bias the sensitivities of aggregate risk with respect to
exposures. They proposed the \emph{sensitivity-implied tail-correlation matrix}, defined
through the second derivatives of the squared aggregate risk at the current portfolio, for which
the square-root formula reproduces the aggregate risk together with all first- and second-order
sensitivities.

The starting point of this paper is the observation that, after a diagonal rescaling, the
sensitivity-implied tail-correlation matrix is exactly the fundamental tensor of Finsler
geometry \cite{BCS}. We call the resulting matrix-valued function of the portfolio the
\emph{fundamental matrix} of the risk measure.\footnote{Not to be confused with the
fundamental matrix of a linear system of ordinary differential equations. The name
emphasises the correspondence with the fundamental tensor; in fixed coordinates this tensor
is simply a symmetric matrix depending on the point.} The geometric facts we use are classical:
the relation between the fundamental tensor and the convexity of the indicatrix is standard in
Finsler geometry \cite{BCS,JS}; and the expression for the curvature of a level set 
\cite{Go}. What is new is their translation into risk management and their use
for three practical questions: how reliable the square-root formula is away from the calibration
portfolio, how capital and its sensitivities can be communicated by a few deterministic
scenarios, and how stable RORAC-optimal portfolio choice is when the fundamental matrix and the
expected returns are estimated with error. Throughout, the model of \cite[Sect.~4.2]{PS} with
five lines of business and Value-at-Risk serves as a running example.

\subsection*{Main results}
\begin{enumerate}[leftmargin=2em]
\item Any factorisation of the fundamental matrix into rank-one terms is a set of deterministic
  scenarios whose losses reproduce capital and all first- and second-order sensitivities; it can
  be chosen such that the first scenario is the Euler allocation and the others are
  capital-neutral. The orthogonal convexity scenarios of Aigner \cite{Ai25} arise in this way
  (Proposition~\ref{prop:scenarios}).
\item In units of the current positions and of money, the fundamental matrix of an elliptical
  model is a covariance matrix in absolute and relative units, respectively, and in stand-alone
  units it is the correlation matrix (Proposition~\ref{prop:coordinates}).
\item The geometry of the manifold of constant risk is described by the fundamental matrix:
  normal, second fundamental form, principal and Gauss--Kronecker curvatures
  (Propositions~\ref{prop:firstorder} and~\ref{prop:secondorder}). The fundamental matrix has
  one more positive eigenvalue than the second fundamental form; in particular the risk function
  is convex if and only if the fundamental matrix is positive semi-definite everywhere
  (Theorem~\ref{thm:signature}, Corollary~\ref{cor:convex}).
\item If no line acts as a hedge, the manifold of constant risk is a ``Pareto front'' of
  portfolios with equal capital that lies in the unit cube in stand-alone units; under
  subadditivity it lies between the simplex and the cube (Section~\ref{sec:monotone}).
\item The fundamental matrix of an elliptical model with centred P\&L is constant and equal to
  the correlation matrix, for every admissible risk measure (Theorem~\ref{thm:elliptical}). The
  norm of the Cartan tensor is half the maximal rate of change of the fundamental matrix, and it
  controls how well the fundamental matrix of one reference portfolio prices the 
  marginal capital of another portfolio
  (Proposition~\ref{prop:cartannorm}, Lemma~\ref{lem:consistency}).
\item If the risk function is monotone and convex, the relative error of the square-root formula
  calibrated at $y$ is bounded on the whole positive orthant by $\tfrac23n\Cb|\hat z-y|^3$, where
  $\Cb$ bounds the Cartan tensor ($y$ the reference portfolio and $\hat z$ another portfolio); without information on $\Cb$ one still has an explicit envelope
  (Theorem~\ref{thm:global}, Proposition~\ref{prop:clipped}).
\item A correction term built from the Cartan tensor makes the square-root formula exact to
  third order; it amounts to moving the fundamental matrix one third of the way along its
  linear trend (Theorem~\ref{thm:thirdorder}).
\item The RORAC-optimal portfolio satisfies $R(y^*)y^*\propto\mu$. Its sensitivity to errors in
  expected returns and in the fundamental matrix is governed by the inverse curvature of the
  manifold of constant risk, and Markowitz optimisation with recalibrated fundamental matrices
  converges quadratically to it (Theorems~\ref{thm:sensitivity} and~\ref{thm:iteration}).
\item The RORAC lost by steering with a mis-calibrated correlation matrix depends only on the
  error in the marginal capital rates at the optimum; for the sensitivity-implied calibration
  at the current portfolio it is of fourth order in the distance to the optimum
  (Corollary~\ref{cor:miscal}).
\end{enumerate}

\subsection*{Related literature}
Euler allocation and the role of derivatives of risk measures are discussed in
\cite{Ta99,Ta,BD,Ka}; the link between Euler allocation and RORAC optimisation goes back to
\cite{Ta99}, and refinements of marginal RORAC for optimisation are studied in \cite{BDW}. For
the square-root formula of Solvency~II see \cite{DAG,Pa17}. Second derivatives of Value-at-Risk
are derived in \cite{GLS}. The present paper assumes, as these works do, that portfolios are
linear combinations of the risks; for non-linear aggregation, where Euler's rule is not
available, see \cite{BTW}. The instability of Markowitz optimisation with respect to estimation
errors is documented in \cite{Mic,BG,CZ,PP}. Benchmark-implied tail correlations go back to
\cite{CKK,Mi}, and the limits of linear correlation outside the elliptical world are described
in \cite{EMS}. Deterministic stress scenarios that reproduce capital are studied in \cite{MS},
whose least-solvent likely event is aligned with the Euler allocation, and in
\cite{AS23,Ai25}, where orthogonal convexity scenarios extend the Solvency~II standard formula
towards an internal model for the own risk and solvency assessment (ORSA). Our notion of second
order is the Taylor expansion in the exposures; it is unrelated to the second-order asymptotics
of diversification benefits for heavy tails \cite{DLS}. Riemannian metrics and curvature on the
simplex of portfolio weights have recently been used to find least-risk reallocation paths
\cite{LM}. There the metric is built mainly from the covariance matrix and a Fisher--Rao
concentration term, it is flat when only covariance risk is priced, and proportional transaction
costs, which would lead to a Finsler metric, are left open. Here the geometry is induced by the
risk measure, and the risk function itself is a conic Minkowski norm, i.e.\ a Finsler metric that
does not depend on the position.

\subsection*{Economic interpretation}
The main results are followed by remarks that translate them into the language of risk
management, and the dictionary in Table~\ref{tab:dictionary} at the end of the paper collects
these translations. The guiding principles are: the manifold of constant risk is the set of
portfolios requiring one unit of capital; its normal is the vector of marginal capital rates;
its tangent vectors are capital-neutral reallocations; and its curvature is the second-order
capital effect of such reallocations.

\subsection*{Notation}
For a sufficiently smooth function $g$ we write $\nabla g$ for its gradient, $H_g$ for its
Hessian matrix and $D^3g$ for its third derivative; $D_wR=\sum_kw_k\partial_kR$ is the
directional derivative of a matrix-valued function. $\la\cdot,\cdot\ra$ is the Euclidean inner product, $\la v,w\ra=v^\T w$; for a
symmetric matrix $B$ we keep the notation $v^\T Bw$ for the associated bilinear form.
Inequalities between vectors are componentwise, $|\cdot|$ is the Euclidean norm, $\|\cdot\|_1$ and $\|\cdot\|_\infty$ are the
$\ell^1$- and $\ell^\infty$-norms, $\|\cdot\|_\op$ is the spectral norm of a matrix, and
$e_1,\dots,e_n$ is the standard basis.

\section{Manifolds of constant risk}\label{sec:model}

Let $X=(X_1,\dots,X_n)^\T$ be a random vector describing the profits and losses (P\&L)
of $n$ risks (risk categories, lines of business, asset classes); positive values are gains,
negative values are losses. We do not assume that $X$ is centred: whether capital refers to the
total or to the unexpected loss is a modelling choice, and in the latter case $X$ stands for the
centred P\&L $X-E[X]$. For $u\in\R^n$ the P\&L of the portfolio is $\la u,X\ra$, and for a risk
measure $\varrho$ the aggregate risk is
\begin{equation}\label{eq:f}
  f(u)=\varrho\big(\la u,X\ra\big).
\end{equation}
As in \cite{Ta,PS}, exposures are scaled such that the current portfolio is $u=\one$; other
normalisations are discussed in Section~\ref{sec:coordinates}.

\subsection{Properties inherited from the risk measure}
In the P\&L convention a risk measure is \emph{monotone} if $Y\le Z$ almost surely implies
$\varrho(Y)\ge\varrho(Z)$ (more profit means less risk), and \emph{cash-invariant} if
$\varrho(Y+c)=\varrho(Y)-c$ for constants $c$. Our main examples are \emph{distortion risk
measures} \cite{Ts}: for a probability measure $\psi$ on $(0,1)$, equivalently for the distortion
function determined by its distribution function,
\[
  \varrho_\psi(Y)=\int_{(0,1)}q_{-Y}(p)\,\psi(dp),
\]
where $q_{-Y}$ is the quantile function of the loss $-Y$. Value-at-Risk at level $\alpha$
corresponds to the Dirac measure $\psi=\delta_\alpha$, Expected Shortfall to the uniform
distribution on $[\alpha,1]$. Every $\varrho_\psi$ is monotone, positively homogeneous,
cash-invariant and comonotonically additive. If $\psi$ has a non-decreasing density,
$\varrho_\psi$ is a \emph{spectral} risk measure in the sense of Acerbi \cite{Ac} and coherent, in
particular subadditive; Value-at-Risk is a distortion risk measure but not spectral.

The following lemma records which properties of $\varrho$ carry over to $f$. Because of the
P\&L convention, monotonicity changes its direction on the way from $\varrho$ to $f$, as in
\cite{Pa17}; a related lemma there treats the converse direction, where a function of several
risk measures is itself a risk measure \cite[Lemma 1]{Pa17}.

\begin{lemma}\label{lem:inherited}
Let $f(u)=\varrho(\la u,X\ra)$.
\begin{enumerate}[label=\textup{(\roman*)}]
\item If $\varrho$ is positively homogeneous, then $f$ is positively homogeneous of degree one.
\item If $\varrho$ is subadditive, then $f$ is subadditive; together with \textup{(i)}, $f$ is
  convex.
\item \emph{Monotonicity for pure-loss positions.} If $\varrho$ is monotone and $X\le0$ almost
  surely, then $f$ is non-decreasing on $[0,\infty)^n$: $u\le v$ implies $f(u)\le f(v)$.
\item \emph{Centring.} If $\varrho$ is cash-invariant, then the risk function of the centred P\&L
  is $f_c(u)=\varrho\big(\la u,X-E[X]\ra\big)=f(u)+\la u,E[X]\ra$. It inherits \textup{(i)},
  \textup{(ii)} and smoothness from $f$ and has the same Hessian, $H_{f_c}=H_f$; in general,
  neither \textup{(iii)} nor the fundamental matrix of Section~\ref{sec:fundmatrix} carries over.
\item If $\varrho$ is positively homogeneous and comonotonically additive and $X_1,\dots,X_n$ are
  comonotone, then $f(u)=\sum_ku_k\varrho(X_k)$ for $u\in[0,\infty)^n$.
\end{enumerate}
\end{lemma}

\begin{proof}
(i) $f(\lambda u)=\varrho(\lambda\la u,X\ra)=\lambda\varrho(\la u,X\ra)$. (ii)
$f(u+v)=\varrho(\la u,X\ra+\la v,X\ra)\le f(u)+f(v)$, and a positively homogeneous,
subadditive function is convex. (iii) For $u\le v$ we have $\la v-u,X\ra\le0$ almost surely, so
$\varrho(\la v,X\ra)\ge\varrho(\la u,X\ra)$. (iv) is cash invariance, and $u\mapsto\la u,E[X]\ra$ is linear;
the fundamental matrix involves $H_{f^2}=2fH_f+2\nabla f\cdot\nabla f^\T$, which changes with the
linear term. (v) For $u\ge0$ the variables $u_kX_k$ are comonotone, so
$\varrho(\sum_ku_kX_k)=\sum_k\varrho(u_kX_k)=\sum_ku_k\varrho(X_k)$ by homogeneity.
\end{proof}

\begin{remark}[Economic interpretation]
Homogeneity and subadditivity of the risk function are inherited directly from the risk
measure. Monotonicity in the exposures is different: it holds for positions that can only lose.
As soon as positions can also gain, increasing one of them may reduce capital, because its
gains offset losses elsewhere; it acts as a hedge. Centring adds the expected P\&L, a linear
function of the exposures; this changes neither homogeneity, nor subadditivity, nor the second
derivatives of $f$, but it does change the dependence structure seen by the square-root formula,
since the latter aggregates capital amounts and these differ by the expected P\&L. For comonotone
risks there is no diversification at all: capital is additive, the manifold of constant risk is
the simplex $\{y\ge0:\|y\|_1=1\}$ in stand-alone units, and the fundamental matrix is
$\one\cdot\one^\T$.
\end{remark}

\subsection{Standing assumption}
Since the closed positive orthant is the domain of main interest, we admit cones that contain
part of their boundary. A \emph{cone} is a set $U\subseteq\R^n\setminus\{0\}$ with
$\lambda U\subseteq U$ for $\lambda>0$. For a convex cone $U$ with non-empty interior we say
that $f\in C^k(U)$ if $f$ is $C^k$ on the interior of $U$ and all its partial derivatives of
order at most $k$ extend continuously to $U$. All identities below that are obtained by
differentiation hold on the interior and then, by continuity, on all of $U$.

\begin{assumption}\label{ass:basic}
$U\subseteq\R^n\setminus\{0\}$ is a convex cone with $(0,\infty)^n\subseteq U$, for instance
$U=[0,\infty)^n\setminus\{0\}$. The function $f\colon U\to\R$ is positively homogeneous of
degree one, $f(\lambda u)=\lambda f(u)$ for $\lambda>0$, belongs to $C^3(U)$, and satisfies
$f>0$ on $U$.
\end{assumption}

Positivity can be verified in the following situations. Let $U_0=[0,\infty)^n\setminus\{0\}$
and write $X^-=(\min\{X_1,0\},\dots,\min\{X_n,0\})^\T$ for the loss parts of the P\&L.

\begin{lemma}[Positivity]\label{lem:positive}
Let $\varrho$ be monotone and positively homogeneous.
\begin{enumerate}[label=\textup{(\roman*)}]
\item \emph{Pure-loss positions.} If $X\le0$ almost surely and $\varrho(X_k)>0$ for all $k$,
  then for $u\in U_0$
  \[
    f(u)\ge\max_k u_k\,\varrho(X_k)>0 ,
  \]
  and $f$ is non-decreasing on $U_0$. This applies to every distortion risk measure, including
  Value-at-Risk.
\item \emph{Risk determined by losses.} If $\varrho(X_k^-)>0$ for all $k$ and
  \begin{equation}\label{eq:positiveparts}
    \varrho\big(\la u,X\ra\big)=\varrho\big(\la u,X^-\ra\big)\qquad(u\in U_0),
  \end{equation}
  then $f(u)\ge\max_ku_k\,\varrho(X_k^-)>0$ on $U_0$, and $f$ is non-decreasing on $U_0$.
\end{enumerate}
\end{lemma}

\begin{proof}
(i) For $u\in U_0$ and every $k$ we have $\la u,X\ra\le u_kX_k$ almost surely, since all terms
are non-positive. Monotonicity and positive homogeneity give
$f(u)\ge\varrho(u_kX_k)=u_k\varrho(X_k)$, and $u_k>0$ for some $k$. Monotonicity of $f$ is
Lemma~\ref{lem:inherited}(iii).
(ii) By \eqref{eq:positiveparts}, $f$ coincides on $U_0$ with $u\mapsto\varrho(\la u,X^-\ra)$,
and $X^-\le0$. Apply (i) to $X^-$.
\end{proof}

Condition \eqref{eq:positiveparts} is a condition on the \emph{portfolios}, not on the
individual risks. It is not enough that each $\varrho(X_k)$ is positive and that the risk
measure only sees the losses of each $X_k$, i.e.\ that its spectrum only charges quantile
levels at which the loss quantiles are positive:

\begin{example}\label{ex:hedge}
(a) Let $Z$ be standard normal, $X_1=Z$, $X_2=-Z$, and $\varrho$ Value-at-Risk or Expected
Shortfall at a level $\alpha>\tfrac12$. Then $\varrho(X_1)=\varrho(X_2)>0$, but
$f(1,1)=\varrho(0)=0$.

(b) Let $\varrho=\mathrm{VaR}_{0.99}$, let $L=100$ with probability $0.02$ and $L=0$ otherwise,
and let $W\in\{0,1\}$ be independent of $L$ with $\Pr(W=1)=\tfrac12$. Put $X_1=-L$ and
$X_2=L-W$. Then $\varrho(X_1)=100$ and $\varrho(X_2)=1$, and the loss quantiles at levels
$p\ge0.99$ of $X_1$, $X_2$ and of $X_1+\tfrac12X_2=-\tfrac12(L+W)$ are all positive, so
Value-at-Risk sees only losses. Nevertheless
$f(1,\tfrac12)=\mathrm{VaR}_{0.99}\big(-\tfrac12(L+W)\big)=50<100=f(1,0)$, although
$(1,\tfrac12)\ge(1,0)$. The second position gains exactly in the scenario $L=100$ that
determines the risk of the first one.
\end{example}

\begin{remark}[Economic interpretation]
Case (i) covers positions that can only lose, such as claims considered without premiums: for
every distortion risk measure, Value-at-Risk included, every non-zero long portfolio of such
positions has positive capital as soon as each line has positive stand-alone capital, and adding
exposure never reduces capital. Case (ii) says that gains do not matter as long as they occur
only in scenarios that do not enter the risk measure of any long portfolio.
Example~\ref{ex:hedge} shows why this has to be required of the portfolios: a position may have
positive stand-alone risk that is determined by its losses alone, and still act as a hedge
within the portfolio, through gains in exactly the scenarios that drive the risk of the other
positions. For centred P\&L neither case applies, and positivity has to be checked directly.
\end{remark}

\begin{definition}
For $c>0$ the \emph{manifold of constant risk} at level $c$ is $\M_{f,c}=\{u\in U:f(u)=c\}$.
The manifold $\M_{f,1}$ is the \emph{indicatrix} of $f$; we call it \emph{the} manifold of
constant risk.
\end{definition}

\begin{lemma}\label{lem:regular}
$\M_{f,1}$ is a $C^3$ hypersurface; if $U$ contains boundary points of the orthant, it is a
hypersurface with boundary and corners. Every ray $\{\lambda u:\lambda>0\}$, $u\in U$, meets it
exactly once, and $\M_{f,c}=c\,\M_{f,1}$ for all $c>0$.
\end{lemma}

\begin{proof}
By Euler's relation $\la\nabla f(u),u\ra=f(u)=1$ on $\M_{f,1}$, so $\nabla f\ne0$ there and
$1$ is a regular value. On the ray through $u$, $f(\lambda u)=\lambda f(u)$ equals $c$
exactly for $\lambda=c/f(u)$.
\end{proof}

\begin{remark}[Economic interpretation]
The manifold of constant risk consists of all portfolios that require exactly one unit of
diversified capital. Since capital scales linearly with the size of a portfolio, this single
hypersurface determines the capital of every portfolio ($f(u)=\lambda$ if and only if
$u/\lambda\in\M_{f,1}$), and all diversification effects are encoded in its shape. If risks
simply added up, it would be a piece of a hyperplane; the more it bulges away from the origin,
the more exposure one unit of capital can carry.
\end{remark}

\subsection{Stand-alone units}
Let $x_k=f(e_k)=\varrho(X_k)$, $x=(x_1,\dots,x_n)^\T$ and $D=\diag(x)$; by
Assumption~\ref{ass:basic}, $x_k>0$. Stand-alone units are the coordinates in which the rest of
the paper is formulated. We pass to $y=Du$, i.e.\ $y_k=u_kx_k$, and set
\begin{equation}\label{eq:F}
  V=DU,\qquad F\colon V\to\R,\qquad F(y)=f(D^{-1}y).
\end{equation}
Since $D$ is a positive diagonal matrix, $V$ is again a convex cone with
$(0,\infty)^n\subseteq V$, and $V=[0,\infty)^n\setminus\{0\}$ if $U$ is. $F$ satisfies
Assumption~\ref{ass:basic} on $V$. We write $\M=\M_{F,1}=D\M_{f,1}$ and
$\Mp=\M\cap(0,\infty)^n$. Then $F(e_k)=f(e_k)/x_k=1$ for all $k$; in particular
$e_k\in\M$ whenever $e_k\in V$, e.g.\ if $V$ is the closed orthant without the origin. The
current portfolio $u=\one$ corresponds to $y=x$.

\begin{remark}[Economic interpretation]
The coordinate $y_k$ is the stand-alone capital that line $k$ would require on its own.
Thus $\|y\|_1$ is the \emph{undiversified} and $F(y)$ the \emph{diversified capital} of
$y$. Every pure portfolio with one unit of stand-alone capital lies on $\M$, and the shape of
$\M$ between the unit vectors displays diversification relative to stand-alone risk. By
Theorem~\ref{thm:elliptical}, these are the coordinates in which the fundamental matrix of an
elliptical model is the correlation matrix. In the terminology of \cite{Pa17}, a monotone and
convex $F$ in stand-alone units is a \emph{normalised diversification function}: monotone,
subadditive, homogeneous, and equal to one on the unit vectors.
\end{remark}

Positive diagonal rescalings preserve the positive orthant, the componentwise order,
monotonicity, convexity and signatures of quadratic forms, but not the Euclidean metric.
Lengths, areas and curvatures depend on the coordinates; we work in stand-alone units
throughout (cf.\ Remark~\ref{rem:ucoords}).

\begin{example}[Running example]\label{ex:running}
We use the model of \cite[Sect.~4.2]{PS}. Five lines of business have claims
$L_k=\Gamma_k+\tfrac12Y$ for $k=1,2,5$ and $L_k=\Gamma_k$ for $k=3,4$, where
$\Gamma_1,\dots,\Gamma_5,Y$ are independent gamma variables with shape parameters
$\tfrac13,\tfrac13,2,2,1$ and $1$ and rate parameters $\tfrac23,\tfrac23,2,2,2$ and $1$; lines
1, 2 and 5 share the common shock $Y$. Capital is the 99.5\% Value-at-Risk of the unexpected
loss, so $X_k=E[L_k]-L_k$ is the centred P\&L and $f(u)=\mathrm{VaR}_{0.995}(\la u,X\ra)$. For each
$u>0$ the portfolio loss is a sum of independent gamma variables, whose distribution we evaluate
with the series of Moschopoulos \cite{Mo}; derivatives are computed by finite differences with
Richardson extrapolation. The stand-alone capitals are
$x=(4.679,\,4.679,\,2.715,\,2.715,\,2.715)$, and the current portfolio requires $f(\one)=8.115$
against an undiversified $17.503$, a diversification ratio of $53.6\%$. In stand-alone units the
current mix on $\M$ is $y_0=x/f(\one)=(0.577,\,0.577,\,0.335,\,0.335,\,0.335)$.

Value-at-Risk is not subadditive in general, and with centred P\&L
Lemma~\ref{lem:positive} does not apply. On 40 randomly sampled mixes $u\in[0.5,1.5]^5$ around
the current portfolio, however, the smallest eigenvalue of the fundamental matrix is $0.41$ and
the smallest marginal capital rate is $0.064$, so $F$ is convex and monotone there. Results that
require convexity or monotonicity are applied to the example under this numerical evidence, not
as a proof.
\end{example}

\section{The fundamental matrix}\label{sec:fundmatrix}

\begin{definition}\label{def:R}
The \emph{fundamental matrix} of $F$ at $y\in V$ is
\[
  R(y)=\tfrac12\,H_{F^2}(y)=\Big(\tfrac12\,\frac{\partial^2F^2}{\partial y_k\,\partial y_\ell}(y)\Big)_{k,\ell=1}^n .
\]
\end{definition}

Paulusch and Schlütter \cite[Prop.~2]{PS} define the sensitivity-implied tail-correlation
matrix by $\rho_{k\ell}=(2x_kx_\ell)^{-1}\partial^2f^2/\partial u_k\partial u_\ell(\one)$.
By the chain rule $\partial^2F^2/\partial y_k\partial y_\ell=(x_kx_\ell)^{-1}\partial^2f^2/
\partial u_k\partial u_\ell$, hence
\begin{equation}\label{eq:PS}
  (\rho_{k\ell})_{k,\ell}=R(x).
\end{equation}
The sensitivity-implied tail-correlation matrix is the fundamental matrix at the current
portfolio; $y\mapsto R(y)$ extends it to all portfolios.

For a Minkowski norm $F$ the fundamental tensor is $g_y=\tfrac12H_{F^2}(y)$ \cite{BCS}, so
$R(y)=g_y$. Classical Finsler geometry requires $g_y>0$ and $F$ to be defined on all of
$\R^n$. In our setting $F$ may be defined only on a cone and $R(y)$ may be indefinite (as for
Value-at-Risk); the appropriate framework is that of conic pseudo-Finsler metrics \cite{JS}.

\begin{lemma}\label{lem:identities}
For $y\in V$ and $\lambda>0$:
\begin{enumerate}[label=\textup{(\roman*)}]
\item $R(y)$ is symmetric;
\item $R(\lambda y)=R(y)$;
\item $R(y)y=F(y)\nabla F(y)$;
\item $y^\T R(y)y=F(y)^2$;
\item $R(y)=\nabla F(y)\cdot\nabla F(y)^\T+F(y)\,H_F(y)$, and $H_F(y)y=0$.
\end{enumerate}
\end{lemma}

\begin{proof} $F$ is $C^2$ by assumption, this implies symmetry (i).
$F^2$ is homogeneous of degree two, so $H_{F^2}$ is homogeneous of degree zero; this is (ii).
Euler's relation for the degree-one map $\nabla F^2$ gives $H_{F^2}(y)y=\nabla F^2(y)=
2F\nabla F$, which is (iii). Pairing with $y$ and using $\la\nabla F,y\ra=F$ gives (iv).
Finally $\tfrac12H_{F^2}=FH_F+\nabla F\cdot\nabla F^\T$, and $H_Fy=0$ is Euler's relation for
the degree-zero map $\nabla F$.
\end{proof}

\begin{theorem}[{\cite[Thm.~1, Prop.~2]{PS}}]\label{thm:approx}
For $y\in V$ let $G_y(z)=\sqrt{z^\T R(y)z}$. Then $G_y^2$ is the second-order Taylor
polynomial of $F^2$ at $y$; in particular $F$ and $G_y$ agree at $y$ to second order.
\end{theorem}

\begin{proof}
With $R=R(y)$ we have $F^2(y)=y^\T Ry$ and $\nabla F^2(y)=2Ry$ by
Lemma~\ref{lem:identities}, so the Taylor polynomial is
$y^\T Ry+2y^\T R(z-y)+(z-y)^\T R(z-y)=z^\T Rz$.
\end{proof}

\begin{remark}[Economic interpretation]\label{rem:identities}
$R(y)$ is the unique matrix for which the square-root formula reproduces the capital of $y$
and all its first- and second-order sensitivities; it describes the dependence structure that
is valid locally around $y$. By Lemma~\ref{lem:identities}(ii) it depends only on the portfolio
\emph{mix}: doubling all exposures doubles capital but leaves $R$ unchanged. This is the
second-order counterpart of the observation in \cite[Lemmas 4, 5]{Pa17} that diversification and
marginal contributions depend only on the composition of a portfolio, not on its size. By (iii),
$\partial_kF(y)=(R(y)y)_k/F(y)$ is the marginal capital of line $k$ per unit of stand-alone
capital, and the Euler allocation is $\mathcal A_k(y)=y_k(R(y)y)_k/F(y)$ with
$\sum_k\mathcal A_k=F$ \cite{Ta99,Ta}. By (v), the fundamental matrix splits into a rank-one
part carrying the marginal capital rates and the Hessian of the risk function, which carries
the change of diversification; scaling the portfolio is flat. For the square-root formula with a
fixed matrix, explicit bounds on the change of marginal capital rates are given in
\cite[Thms 5, 6]{Pa17}.
\end{remark}

\begin{example}\label{ex:R}
In the running example, the fundamental matrix at the current portfolio is
\[
  R(y_0)=\begin{pmatrix}
  0.999&-0.035&-0.049&-0.049&0.243\\
  -0.035&0.999&-0.049&-0.049&0.243\\
  -0.049&-0.049&0.649&0.013&-0.036\\
  -0.049&-0.049&0.013&0.649&-0.036\\
  0.243&0.243&-0.036&-0.036&1.021
  \end{pmatrix},
\]
which reproduces the sensitivity-implied matrix of \cite{PS}. The marginal capital rates are
$\nabla F(y_0)=R(y_0)y_0=(0.605,\,0.605,\,0.153,\,0.153,\,0.598)$, and the Euler allocation of
$f(\one)=8.115$ is $(2.830,\,2.830,\,0.416,\,0.416,\,1.623)$. Small negative entries appear
although all claims are non-negatively dependent. The diagonal differs from one: by
\cite[Prop.~5]{PS}, the square-root formula calibrated at the current portfolio understates the
stand-alone capital of lines 3 and 4 by $1-\sqrt{0.649}=19.4\%$. Section~\ref{sec:cartan}
explains this deviation through the rate of change of $R$.
\end{example}

\subsection{Three natural coordinate systems}\label{sec:coordinates}
The fundamental matrix depends on the units in which exposures are measured. Besides stand-alone
units, two other normalisations are common, and each leads to a familiar object in the
elliptical case.

\begin{enumerate}[label=\textup{(\alph*)},leftmargin=2em]
\item \emph{Current portfolio $=\one$.} In the coordinates $u$ of \eqref{eq:f}, $X_k$ is the
  P\&L of line $k$ as currently held, and $u_k$ is the multiple of the current position. The
  fundamental matrix is $R_U(u)=\tfrac12H_{f^2}(u)$.
\item \emph{Amounts of money.} Let $q_k>0$ be the amount invested in line $k$ in the current
  portfolio (market value, premium volume, or another monetary exposure measure),
  $Q=\diag(q)$, and $\tilde X=Q^{-1}X$ the P\&L per unit of money. In the coordinates
  $\theta=Qu$, i.e.\ amounts invested, the risk function is
  $f_Q(\theta)=f(Q^{-1}\theta)=\varrho(\la\theta,\tilde X\ra)$ with fundamental matrix
  $R_Q(\theta)=\tfrac12H_{f_Q^2}(\theta)$.
\item \emph{Stand-alone units} $y=Du$, with fundamental matrix $R(y)$ as in
  Definition~\ref{def:R}.
\end{enumerate}

\begin{proposition}\label{prop:coordinates}
The three fundamental matrices are related by diagonal congruences,
\[
  R_U(u)=Q\,R_Q(Qu)\,Q=D\,R(Du)\,D .
\]
In the elliptical case of Theorem~\ref{thm:elliptical}, with $\Sigma$ the covariance matrix of
$X$ and $c_\varrho>0$ the constant determined by the risk measure,
\[
  R_U\equiv c_\varrho^2\,\Sigma,\qquad R_Q\equiv c_\varrho^2\,Q^{-1}\Sigma Q^{-1},\qquad R\equiv P,
\]
where $Q^{-1}\Sigma Q^{-1}$ is the covariance matrix of the P\&L per unit of money $\tilde X$ and
$P$ is the correlation matrix.
\end{proposition}

\begin{proof}
For $g(u)=h(Bu)$ with an invertible diagonal $B$, the chain rule gives
$H_{g^2}(u)=B\,H_{h^2}(Bu)\,B$; apply it with $B=Q$ and $B=D$. In the elliptical case
$f(u)=c_\varrho\sqrt{u^\T\Sigma u}$, hence
$f_Q(\theta)=c_\varrho\sqrt{\theta^\T Q^{-1}\Sigma Q^{-1}\theta}$, and the last identity is
Theorem~\ref{thm:elliptical}.
\end{proof}

\begin{remark}[Economic interpretation]
In elliptical models the fundamental matrix is, up to the factor $c_\varrho^2$ that depends only
on the risk measure, a covariance matrix in \emph{absolute units} when exposures are multiples of
the current positions, a covariance matrix in \emph{relative units} (P\&L per unit of money,
i.e.\ returns) when exposures are amounts of money, and the correlation matrix in stand-alone
units. In general, the fundamental matrix in the first two systems plays the role of a local
covariance matrix scaled by the risk measure. The first answers the question of how much capital
an additional fraction of an existing position costs; the second answers it per unit of money
invested, which is the relevant scale for return on risk adjusted capital. Stand-alone units remove both
the scale of the positions and the factor $c_\varrho^2$ and isolate the dependence structure.
Signature, convexity, monotonicity and the vanishing of the Cartan tensor do not depend on the
choice, since diagonal congruences preserve them; lengths and curvature values do.
\end{remark}

\subsection{Scenario representation}\label{sec:scenarios}
A positive semi-definite matrix is a sum of terms $s\cdot s^\T$, so that its quadratic form is a sum of squares, $z^\T Rz=\sum_i\la s_i,z\ra^2$.
For the
fundamental matrix, each rank-one term is a deterministic scenario, and the square-root formula
becomes the length of the vector of scenario losses. The following construction is adapted to
prescribed reallocations; it is the one of Aigner and Schlütter \cite{AS23,Ai25}, written in
terms of the fundamental matrix.

\begin{proposition}\label{prop:scenarios}
Let $y\in V$, $R=R(y)$, and let $w_1=y,w_2,\dots,w_m$ be vectors with $w_i^\T Rw_j=0$ for
$i\ne j$ and $w_i^\T Rw_i>0$. Put
\[
  s_i=\frac{R\,w_i}{\sqrt{w_i^\T Rw_i}},\qquad R_m=\sum_{i=1}^ms_i\cdot s_i^\T,\qquad
  G_m(z)=\sqrt{z^\T R_mz}=\Big(\sum_{i=1}^m\la s_i,z\ra^2\Big)^{1/2}.
\]
\begin{enumerate}[label=\textup{(\roman*)}]
\item The first scenario is the vector of marginal capital rates, $s_1=\nabla F(y)$, and the
  others are capital-neutral to first order: $\la\nabla F(y),w_i\ra=0$ for $i\ge2$.
\item $G_m(y)=F(y)$ and $\nabla G_m(y)=\nabla F(y)$, and
  \[
    w^\T R_mw'=w^\T Rw'\qquad\text{for all }w,w'\in\operatorname{span}\{w_1,\dots,w_m\};
  \]
  i.e.\ $G_m$ reproduces capital, all first-order sensitivities, and the second-order
  sensitivities along the chosen reallocations.
\item If $m=n$, which requires $R$ to be positive definite, then $R_n=R$ and $G_n=G_y$; moreover
  $\sum_{i\ge2}s_i\cdot s_i^\T=F(y)\,H_F(y)$.
\end{enumerate}
\end{proposition}

\begin{proof}
(i) $s_1=Ry/\sqrt{y^\T Ry}=F\nabla F/F$ by Lemma~\ref{lem:identities}(iii),(iv), and
$\la\nabla F(y),w_i\ra=y^\T Rw_i/F(y)=0$. (ii) We have
$\la s_i,w_j\ra=\delta_{ij}\sqrt{w_i^\T Rw_i}$, hence
$w_j^\T R_mw_k=\delta_{jk}\,w_j^\T Rw_j=w_j^\T Rw_k$, and bilinearity extends this to the span. In particular $G_m(y)^2=y^\T Ry=F(y)^2$ and
$\nabla G_m^2(y)=2R_my=2s_1\la s_1,y\ra=2F\nabla F=\nabla F^2(y)$. (iii) If $m=n$, the $w_i$ form a
basis and $R_n$ and $R$ agree as bilinear forms; a basis of $R$-orthogonal vectors with
$w_i^\T Rw_i>0$ exists if and only if $R>0$. The last identity is
$R-s_1\cdot s_1^\T=R-\nabla F\cdot\nabla F^\T=FH_F$ by Lemma~\ref{lem:identities}(v).
\end{proof}

A natural choice of $w_2,\dots,w_n$ are the principal directions of the manifold of constant
risk (Proposition~\ref{prop:secondorder}): they are orthonormal, capital-neutral and
$R$-orthogonal, and then $w_i^\T Rw_i=\kappa_i/h$ is the second-order capital cost of the
reallocation along the $i$-th principal direction.

\begin{remark}[Economic interpretation]\label{rem:scenarios}
Read $\la s_i,z\ra$ as the loss, in units of capital, that the portfolio $z$ suffers in the
deterministic scenario $s_i$. The square-root formula then says: capital is the Euclidean length
of the vector of scenario losses. The first scenario is the Euler scenario, the vector of
marginal capital rates; on its own it gives the linear, Euler-priced capital, which is exact for
the current portfolio and its first-order sensitivities but ignores that diversification changes
when the mix changes. This is consistent with \cite{MS}, where the most likely scenario that
exhausts capital is aligned with the Euler allocation. The remaining scenarios hit only
capital-neutral reallocations and carry exactly the change of diversification, the term
$F\,H_F$; they are the second-order part of the scenario set. A few scenarios suffice for the
reallocations one actually considers. For the ORSA, where deterministic scenarios are a common
way to communicate model results, this gives a construction of scenarios that is consistent
with capital and its sensitivities.

Aigner \cite{Ai25} applies the construction to the residual $f_{\mathrm{diff}}=f_{\mathrm{true}}
-f_{\mathrm{SF}}$ between an internal model and the Solvency~II standard formula, with weights
$w_i$ that represent business decisions, and approximates $f_{\mathrm{true}}$ by
$f_{\mathrm{SF}}+G_m$. In our language, his orthogonal convexity scenarios factorise the
fundamental matrix of $f_{\mathrm{diff}}$ in the coordinates ``current portfolio $=\one$''. Two
points deserve attention. First, $f_{\mathrm{diff}}$ is a difference of two risk functions and
need not be convex, so its fundamental matrix may be indefinite; only reallocations with
$w_i^\T Rw_i>0$ can be represented, and Theorem~\ref{thm:signature} tells how many such
directions exist. Second, the fundamental matrix of $f_{\mathrm{diff}}$ is not the difference of
the fundamental matrices of $f_{\mathrm{true}}$ and $f_{\mathrm{SF}}$. The error bounds of
Section~\ref{sec:global} apply to $f_{\mathrm{diff}}$ as to any risk function and quantify how far
from the calibration portfolio such scenario extensions remain reliable.
\end{remark}

\begin{example}\label{ex:scenarios}
For the running example, Table~\ref{tab:scenarios} shows the Euler scenario and the four
curvature scenarios obtained from the principal directions at $y_0$. The largest curvature
belongs to swapping exposure between the twin lines 1 and 2, the smallest to swapping between
the independent twin lines 3 and 4. The five scenarios reproduce $R(y_0)$ exactly.
\end{example}

\begin{table}[ht]
\centering
\caption{Scenario representation of $R(y_0)$ in the running example: loss per unit of
stand-alone capital in each line. Scenarios 2--5 belong to the principal directions $w_i$ with
principal curvatures $\kappa_i$ (Proposition~\ref{prop:secondorder}); signs of these scenarios
are arbitrary.}\label{tab:scenarios}
\small
\begin{tabular}{@{}lrrrrrr@{}}
\toprule
Scenario & Line 1 & Line 2 & Line 3 & Line 4 & Line 5 & $\kappa_i$\\
\midrule
1: Euler (marginal capital rates) & 0.605 & 0.605 & 0.153 & 0.153 & 0.598 & --\\
2: swap 1 $\leftrightarrow$ 2 & 0.719 & $-0.719$ & 0 & 0 & 0 & 0.970\\
3: lines 3, 4 vs.\ line 5 & $-0.177$ & $-0.177$ & 0.530 & 0.530 & $-0.449$ & 0.690\\
4: line 5 vs.\ lines 1, 2 & $-0.292$ & $-0.292$ & 0.163 & 0.163 & 0.680 & 0.634\\
5: swap 3 $\leftrightarrow$ 4 & 0 & 0 & $-0.564$ & 0.564 & 0 & 0.597\\
\bottomrule
\end{tabular}
\end{table}

\section{Geometry of the manifold of constant risk}\label{sec:geometry}

Fix $y\in\M$ and write $R=R(y)$. We orient $\M$ by the normal pointing away from the origin;
with this convention convex $F$ have non-negative curvature.

\begin{proposition}\label{prop:firstorder}
\begin{enumerate}[label=\textup{(\roman*)}]
\item \emph{Gradient and unit normal:} $\nabla F(y)=Ry$ and $\nu=Ry/|Ry|$.
\item \emph{Tangent space:} $T_y\M=\{v:y^\T Rv=0\}$, the $R$-orthogonal complement of $y$.
\item \emph{Support function}, i.e.\ the distance of the tangent hyperplane from the origin:
  $h=\la y,\nu\ra=1/|Ry|$.
\item \emph{Tangent hyperplane:} $y+T_y\M=\{z:\la Ry,z\ra=1\}$.
\end{enumerate}
\end{proposition}

\begin{proof}
(i) is Lemma~\ref{lem:identities}(iii) with $F(y)=1$, and (ii) holds since $\M$ is a level set
of $F$. (iii) follows from $y^\T Ry=1$, and (iv) from $\la\nabla F(y),y\ra=1$.
\end{proof}

\begin{remark}[Economic interpretation]
The normal points in the direction of the vector of marginal capital rates. Tangent vectors
are first-order \emph{capital-neutral reallocations}; if no line acts as a hedge
($\nabla F\ge0$, Section~\ref{sec:monotone}), some lines grow and others shrink, in proportions
given by marginal capital. The support function is the reciprocal length of the marginal-capital
vector. The tangent hyperplane is the linear capital rule that charges each line its marginal
rate; its intercept $1/(Ry)_k$ is the stand-alone amount of line $k$ that costs one unit of
capital at this rate.
\end{remark}

Before stating the second-order formulas we recall the curvature quantities of a
hypersurface, with the sign convention fixed above.
\begin{itemize}
\item The \emph{second fundamental form} $\II_y$ is a symmetric bilinear form on $T_y\M$
  that measures how $\M$ bends away from its tangent hyperplane: near $y$,
  \[
    \M\ni y+v-\tfrac12\,\II_y(v,v)\,\nu+o(|v|^2),\qquad v\in T_y\M .
  \]
  For a sphere of radius $r$ one has $\II_y(v,v)=|v|^2/r$.
\item The \emph{shape operator} (Weingarten map) $S_y\colon T_y\M\to T_y\M$ is the
  self-adjoint map with $\la S_yv,w\ra=\II_y(v,w)$. It describes how the unit normal turns:
  $S_yv$ is the derivative of $\nu$ in the direction $v$.
\item The \emph{principal curvatures} $\kappa_1,\dots,\kappa_{n-1}$ are the eigenvalues of
  $S_y$, i.e.\ the extremal curvatures of curves cut out of $\M$ by planes containing $\nu$; the
  eigenvectors are the \emph{principal directions}.
\item The \emph{Gauss--Kronecker curvature} $K$ is the product of the principal curvatures. If
  all principal curvatures are positive, $K>0$; $K<0$ means that an odd number of them is
  negative. For $n=3$ the sign of $K$ distinguishes bowl-shaped ($K>0$) from saddle-shaped
  ($K<0$) points.
\end{itemize}

\begin{proposition}\label{prop:secondorder}
Let $\Pi=I-\nu\cdot\nu^\T$ be the orthogonal projection onto $T_y\M$. The curvature quantities of
$\M$ at $y$ are given by the fundamental matrix $R=R(y)$ as follows.
\begin{enumerate}[label=\textup{(\roman*)}]
\item \emph{Second fundamental form:} $\II_y(v,w)=h\,v^\T Rw$ for $v,w\in T_y\M$.
\item \emph{Shape operator and principal curvatures:} $S_y=h\,\Pi R\Pi|_{T_y\M}$; the principal
  curvatures $\kappa_1,\dots,\kappa_{n-1}$ are its eigenvalues.
\item \emph{Gauss--Kronecker curvature:}
  $K(y)=\kappa_1\cdots\kappa_{n-1}=\det R\cdot h^{n+1}=\dfrac{\det R}{|Ry|^{n+1}}$.
\end{enumerate}
Here $h=1/|Ry|$ is the support function of Proposition~\ref{prop:firstorder}.
\end{proposition}

\begin{proof}
(i) For a level set, $\II(v,w)=H_F(v,w)/|\nabla F|$ \cite{Go}, and $H_F(v,w)=v^\T Rw$ for tangent
$v,w$ by Lemma~\ref{lem:identities}(v), since $\la\nabla F,v\ra=0$. (ii) follows from (i) and
$\la S_yv,w\ra=\II_y(v,w)$.

(iii) This is the bordered-Hessian formula for the Gauss--Kronecker curvature of a level set
\cite{Go}, simplified by homogeneity. Put $b=Ry$ and
$\mathcal B=\begin{psmallmatrix}R&b\\b^\T&0\end{psmallmatrix}$. Since
$\det\mathcal B=-b^\T\operatorname{adj}(R)\,b$ and $R\operatorname{adj}(R)=\det R\cdot I$,
\[
  \det\mathcal B=-y^\T R\operatorname{adj}(R)Ry=-\det R\cdot y^\T Ry=-\det R .
\]
On the other hand, let $O=[\nu\,|\,t_1,\dots,t_{n-1}]$ be orthogonal. Conjugation with
$\diag(O,1)$ leaves $\det\mathcal B$ unchanged and maps $b$ to $|b|e_1$; Laplace expansion along
the last row and column gives $\det\mathcal B=-|b|^2\det(t_i^\T Rt_j)_{i,j}$. Since
$(t_i^\T Rt_j)=h^{-1}S_y$ and $|b|=h^{-1}$, we get $-\det R=-h^{-(n+1)}\det S_y$. No
invertibility of $R$ is needed.
\end{proof}

\begin{remark}\label{rem:ucoords}
In exposure coordinates all formulas hold with $R$ replaced by
$\tfrac12H_{f^2}(u)=D\,R(Du)\,D$.
\end{remark}

By Lemma~\ref{lem:identities}(v), for $v\in T_y\M$,
\begin{equation}\label{eq:secondordercapital}
  F(y+tv)=1+\tfrac{t^2}{2}\,v^\T R\,v+O(t^3).
\end{equation}

\begin{remark}[Economic interpretation]
By \eqref{eq:secondordercapital}, $h^{-1}\II(v,v)=v^\T Rv$ is the \emph{second-order capital
cost of the capital-neutral reallocation $v$}. If it is positive, moving away from the current
mix along $v$ in either direction costs capital: the mix is locally diversification-optimal
along $v$ relative to marginal-capital pricing. If it is negative, concentration along $v$
saves capital. Principal directions are the reallocations with extremal second-order effect.
The sign of $K$ is that of $\det R$; if $R$ is positive definite, $\det R$ is the
\emph{generalised variance} of the fundamental matrix, and $K$ grows with it and falls with the
length of the marginal-capital vector.
\end{remark}

\subsection{Signature and convexity}

Recall that the \emph{signature} of a symmetric bilinear form $B$ on a finite-dimensional
real vector space is the triple $\sig B=(n_+,n_-,n_0)$ of the numbers of positive,
negative and zero eigenvalues of any matrix representing $B$; by Sylvester's law of inertia it
does not depend on the basis. For forms $B_1$, $B_2$ on spaces $W_1$, $W_2$, the orthogonal sum
$B_1\oplus B_2$ on $W_1\oplus W_2$ is
$(B_1\oplus B_2)(w_1+w_2,w_1'+w_2')=B_1(w_1,w_1')+B_2(w_2,w_2')$; its signature is the
componentwise sum, and we write $\sig B_1\oplus\sig B_2$ for it. Finally, $(+1)$ denotes the
signature $(1,0,0)$. Thus $\sig R(y)=(+1)\oplus\sig\II_y$ in
Theorem~\ref{thm:signature} means: if $\II_y$ has $p$ positive, $q$ negative and $r$ zero
eigenvalues, then $R(y)$ has $p+1$ positive, $q$ negative and $r$ zero eigenvalues.

\begin{theorem}\label{thm:signature}
Every $z\in\R^n$ decomposes uniquely as $z=\alpha y+v$ with $v\in T_y\M$, and
\[
  z^\T Rz=\alpha^2+v^\T Rv=\alpha^2+h^{-1}\II_y(v,v).
\]
Consequently $\sig R(y)=(+1)\oplus\sig\II_y$. In particular $R(y)$ is positive semi-definite
\textup{(}definite\textup{)} if and only if $\II_y$ is positive semi-definite
\textup{(}definite\textup{)}; if $R(y)$ is positive definite, $\M$ is strictly convex near $y$.
Moreover $\operatorname{sign}\det R(y)=\operatorname{sign}K(y)$.
\end{theorem}

\begin{proof}
Since $\la\nabla F(y),y\ra=1$, we have $y\notin T_y\M$ and $\R^n=\R y\oplus T_y\M$. The cross
term $y^\T Rv=\la\nabla F(y),v\ra$ vanishes, $y^\T Ry=1$, and $v^\T Rv=h^{-1}\II(v,v)$ by
Proposition~\ref{prop:secondorder}(i). Hence, in a basis $y,t_1,\dots,t_{n-1}$ with
$t_i\in T_y\M$, the form $z\mapsto z^\T R(y)z$ is represented by the block matrix
\[ \begin{pmatrix}1&0\\0&h^{-1}(\II_y(t_i,t_j))_{i,j}\end{pmatrix}, \] 
and since $h>0$
the signature statement follows from Sylvester's law of inertia. A positive definite second
fundamental form implies local strict convexity of a hypersurface; the converse fails, which is
why the semi-definite case is stated for $\II_y$ only. The last claim follows from
Proposition~\ref{prop:secondorder}(iii).
\end{proof}

\begin{corollary}\label{cor:convex}
$F$ is convex on $V$ if and only if $R(y)$ is positive semi-definite for all $y\in V$.
\end{corollary}

\begin{proof}
By homogeneity we may take $y\in\M$. With the decomposition of Theorem~\ref{thm:signature},
$H_F(y)(z,z)=z^\T Rz-\la\nabla F,z\ra^2=\alpha^2+v^\T Rv-\alpha^2=v^\T Rv$. Hence
$H_F(y)$ is positive semi-definite if and only if $R(y)$ is, and a $C^2$ function on a convex set is convex if and
only if its Hessian is positive semi-definite everywhere.
\end{proof}

\begin{remark}[Economic interpretation]
Corollary~\ref{cor:convex} contains the statement of \cite[Prop.~3]{PS} that convex risk
functions, in particular those of coherent risk measures, yield positive semi-definite
sensitivity-implied matrices, together with its converse. As the radial direction always
contributes $+1$, $R(y)\ge0$ says \emph{exactly} that no capital-neutral reallocation reduces
capital at second order. The indefinite matrix found for Value-at-Risk in \cite[Sect.~4.3]{PS}
means that the VaR manifold of constant risk is not convex at the calibration portfolio: in some
directions concentration saves capital, which is the differential form of the failure of
subadditivity. The number of negative eigenvalues of $R(y)$ counts these directions.
\end{remark}

\begin{example}\label{ex:geometry}
At the current mix $y_0$ of the running example, the eigenvalues of $R(y_0)$ are
$0.610,\,0.636,\,0.685,\,1.034,\,1.353$, so $R(y_0)$ is positive definite and $\M$ is strictly
convex near $y_0$. The support function is $h=0.938$, the principal curvatures are
$0.970,\,0.690,\,0.634,\,0.597$ (Table~\ref{tab:scenarios}), and $K=\det R(y_0)\,h^6=0.254$. 
The smallest principal curvature, 0.597, is far from zero: every capital-neutral reallocation costs capital at second order, and there is no flat direction in which the optimum of Section 8 would be poorly determined.
\end{example}

\section{Monotonicity}\label{sec:monotone}

In this section and in Section~\ref{sec:global} we assume that $V=[0,\infty)^n\setminus\{0\}$;
in particular $e_k\in\M$ for all $k$. $F$ is called \emph{monotone} if $y\le z$ implies
$F(y)\le F(z)$ for $y,z\in V$. For $C^1$ functions this is equivalent to $\nabla F\ge0$ on
$(0,\infty)^n$.

\begin{proposition}\label{prop:monR}
$F$ is monotone if and only if $R(y)y\ge0$ for all $y\in(0,\infty)^n$, i.e.\ if and only if
$\nu(\Mp)\subseteq S^{n-1}\cap[0,\infty)^n$.
\end{proposition}

\begin{proof}
We first show that $F$ is monotone if and only if $\nabla F\ge0$ on $(0,\infty)^n$. If $F$ is
monotone and $y\in(0,\infty)^n$, then $F(y+te_k)\ge F(y)$ for $t>0$, hence
$\partial_kF(y)=\lim_{t\downarrow0}\big(F(y+te_k)-F(y)\big)/t\ge0$. Conversely, let
$\nabla F\ge0$ on $(0,\infty)^n$, and first let $y\le z$ with $y,z\in(0,\infty)^n$. The
segment $\gamma(t)=y+t(z-y)$, $t\in[0,1]$, lies in the convex set $(0,\infty)^n$, and
\[
  F(z)-F(y)=\int_0^1\la\nabla F(\gamma(t)),z-y\ra\,dt\ge0,
\]
since both $\nabla F(\gamma(t))$ and $z-y$ are non-negative. For general $y\le z$ in $V$ we have
$y+\varepsilon\one\le z+\varepsilon\one$ with both points in $(0,\infty)^n$ for $\varepsilon>0$,
so $F(y+\varepsilon\one)\le F(z+\varepsilon\one)$, and $\varepsilon\downarrow0$ gives
$F(y)\le F(z)$ by continuity of $F$ on $V$.

By Lemma~\ref{lem:identities}(iii), $\nabla F(y)=R(y)y/F(y)$ with $F(y)>0$, so
$\nabla F(y)\ge0$ if and only if $R(y)y\ge0$. Finally, for $y\in\Mp$ we have
$\nu(y)=R(y)y/|R(y)y|$ by Proposition~\ref{prop:firstorder}, and $R(y)y\ne0$ since
$y^\T R(y)y=1$; as $R(\lambda y)=R(y)$, the condition on $(0,\infty)^n$ is the same as the
condition on $\Mp$.
\end{proof}

\begin{proposition}\label{prop:antichain}
Let $F$ be monotone and $y\in\Mp$. Then $T_y\M$ contains no vector in $(0,\infty)^n$, and
there are no $y,z\in\Mp$ with $y<z$ in every component.
\end{proposition}

\begin{proof}
We have $\nabla F(y)\ge0$ and $\nabla F(y)\ne0$, since $\la\nabla F(y),y\ra=1$; hence
$\la\nabla F(y),w\ra>0$ for $w\in(0,\infty)^n$. If $y<z$, the path $\gamma(t)=y+t(z-y)$ stays in
the open orthant, $F(\gamma(t))\ge1$ by monotonicity, so $\nabla F(\gamma(t))\ne0$ and
$\frac{d}{dt}F(\gamma(t))=\la\nabla F,z-y\ra>0$. Thus $F(z)>F(y)$.
\end{proof}

\begin{proposition}\label{prop:box}
If $F$ is monotone, then $\Mp\subseteq(0,1]^n$. If $F$ is in addition subadditive, then
$\|y\|_1\ge1$ on $\Mp$.
\end{proposition}

\begin{proof}
$1=F(y)\ge F(y_ke_k)=y_k$, and $1=F(y)\le\sum_ky_kF(e_k)=\|y\|_1$.
\end{proof}

\begin{remark}[Economic interpretation]
The monotonicity axiom for $\varrho$ does not by itself imply monotonicity of $F$: increasing
exposure to a position whose gains coincide with losses of the rest of the portfolio may reduce
capital. Monotonicity of $F$ means that at the margin \emph{no line acts as a hedge}; all Euler
allocations are non-negative. By Lemma~\ref{lem:inherited}(iii) it holds automatically for
pure-loss positions; in general it is a genuine assumption. For square-root formulas
$\sqrt{y^\T By}$ with positive semi-definite $B$ it holds if and only if all entries of $B$
are non-negative \cite[Thm 2]{Pa17}. Without hedges, moving along the manifold of constant risk
is always a trade-off between lines, and no unit-capital portfolio dominates another in every
line: $\Mp$ is a ``Pareto front'' of exposure combinations. Moreover, a portfolio requiring one
unit of capital contains no line with more than one unit of stand-alone capital. Under
subadditivity, $\Mp$ lies between the simplex $\Delta=\{y\ge0:\|y\|_1=1\}$, which corresponds to
additive (comonotonic) risks, and the upper faces of the unit cube, which correspond to the
extreme case $F(y)=\max_ky_k$. The diversification ratio $1-F(y)/\|y\|_1=1-1/\|y\|_1$ measures
the position in between.
\end{remark}

\begin{example}\label{ex:monotone}
In the running example all marginal capital rates are positive near the current portfolio
(Example~\ref{ex:running}), so no line acts as a hedge there, although $R(y_0)$ has negative
entries. The current mix has $\|y_0\|_\infty=0.577$ and $\|y_0\|_1=2.157$, i.e.\ a diversification
ratio of $1-1/2.157=53.6\%$.
\end{example}

\section{Ellipticity and the Cartan tensor}\label{sec:cartan}

\subsection{The elliptical case}\label{sec:elliptical}

\begin{theorem}\label{thm:elliptical}
Let $X$ be elliptical with $E[X]=0$ and positive definite covariance matrix $\Sigma$ (for
instance, $X$ is the centred P\&L of an elliptical model), and let $\varrho$ be
positively homogeneous and law-invariant with $c_\varrho=\varrho(X_k)/\sqrt{\Sigma_{kk}}>0$, the
ratio of stand-alone capital to standard deviation, which is the same for all $k$.
Let $P_{k\ell}=\Sigma_{k\ell}/\sqrt{\Sigma_{kk}\Sigma_{\ell\ell}}$.
Then $F(y)=\sqrt{y^\T Py}$ and $R(y)\equiv P$.
\end{theorem}

\begin{proof}
For elliptical distributions with mean zero, all portfolios have the same law up to scale:
$\la u,X\ra$ has the law of $\sqrt{u^\T\Sigma u}\,Z$ for a random variable $Z$ that does not
depend on $u$ \cite{MFE}. Hence $f(u)=c_\varrho\sqrt{u^\T\Sigma u}$ with
$c_\varrho=\varrho(Z)=\varrho(X_k)/\sqrt{\Sigma_{kk}}$, and $x_k=c_\varrho\sqrt{\Sigma_{kk}}$, and
\[
  F(y)=c_\varrho\Big(\sum_{k,\ell}\frac{y_k}{c_\varrho\sqrt{\Sigma_{kk}}}\,\Sigma_{k\ell}\,
  \frac{y_\ell}{c_\varrho\sqrt{\Sigma_{\ell\ell}}}\Big)^{1/2}=\sqrt{y^\T Py}.
\]
Since $F^2$ is quadratic, $R=\tfrac12H_{F^2}=P$.
\end{proof}

\begin{remark}[Economic interpretation]
The constant $c_\varrho$ cancels: Value-at-Risk, Expected Shortfall and every other admissible
risk measure yield the same fundamental matrix. It depends on the dependence structure alone and
has ones on the diagonal, which is why stand-alone units are the natural coordinates. The
square-root formula is globally exact, $\M$ is the ellipsoid $y^\T Py=1$, and
$K=\det P/|Py|^{n+1}$. With finite second moments $P$ is the Pearson correlation matrix, in
line with \cite[Examples A, B]{PS}; outside the elliptical world linear correlation loses this
role \cite{EMS}. $F$ is monotone if and only if $P\ge0$ entrywise \cite[Thm 2]{Pa17}; negative
correlations are exactly what makes a line a hedge. The assumption $E[X]=0$ matters: for
uncentred P\&L with mean $m$ one has $f(u)=c_\varrho\sqrt{u^\T\Sigma u}-\la u,m\ra$, and $R$ depends
on the mix even for normal risks (Lemma~\ref{lem:inherited}(iv)).
\end{remark}

\subsection{The Cartan tensor}

\begin{definition}
The \emph{Cartan tensor} of $F$ at $\xi$ is the symmetric trilinear form
$C_\xi=\tfrac14D^3(F^2)(\xi)$. In coordinates,
\begin{equation}\label{eq:Cijk}
  C_{ijk}(\xi)=\tfrac12\,\partial_kR_{ij}(\xi),\qquad
  C_\xi(u,v,w)=\tfrac12\,u^\T\big(D_wR(\xi)\big)v .
\end{equation}
\end{definition}

\begin{lemma}\label{lem:cartan}
$C$ is totally symmetric; in particular $\partial_kR_{ij}=\partial_iR_{kj}$. Moreover
$C_\xi(\xi,\cdot,\cdot)=0$, i.e.\ $\big(D_wR(\xi)\big)\xi=0$ for all $w$, and
$C_{\lambda\xi}=\lambda^{-1}C_\xi$ for $\lambda>0$.
\end{lemma}

\begin{proof}
$C$ is a third derivative, hence symmetric. Since $R$ is homogeneous of degree zero, Euler's
relation gives $D_\xi R(\xi)=0$, so $C_\xi(\cdot,\cdot,\xi)=0$, and by symmetry
$C_\xi(\xi,\cdot,\cdot)=0$. Finally $DR$ is homogeneous of degree $-1$.
\end{proof}

\begin{remark}[Economic interpretation]
The Cartan tensor measures how fast the fundamental matrix changes when the portfolio mix
changes; scaling the portfolio does not change the fundamental matrix, i.e.\ $R(\lambda\xi)=R(\xi)$ for $\lambda>0$, so
that $D_\xi R(\xi)=0$, or equivalently $C_\xi(\xi,\cdot,\cdot)=0$. The symmetry $\partial_kR_{ij}=
\partial_iR_{kj}$ and the identity $(D_wR(\xi))\xi=0$ are consistency conditions: not every
smooth field of symmetric matrices is the fundamental matrix of a risk function. For fundamental
matrices estimated at several portfolios they provide plausibility checks.
\end{remark}

\begin{proposition}\label{prop:constant}
On a connected cone the following are equivalent: \textup{(i)} $C\equiv0$; \textup{(ii)} $R$
is constant; \textup{(iii)} $F(y)=\sqrt{y^\T Py}$ for a constant symmetric matrix $P$. If
$e_k\in V$, then $P_{kk}=1$.
\end{proposition}

\begin{proof}
(i)$\Leftrightarrow$(ii) by \eqref{eq:Cijk}, (ii)$\Rightarrow$(iii) by
Lemma~\ref{lem:identities}(iv), (iii)$\Rightarrow$(ii) directly, and if $e_k\in V$, then
$P_{kk}=e_k^\T R(e_k)e_k=F(e_k)^2=1$.
\end{proof}

If $e_k\in V$, the diagonal of $R$ is controlled by $C$. In stand-alone units
$R(e_k)_{kk}=F(e_k)^2=1$, and along any path $\gamma$ in $V$ from $e_k$ to $y$ the fundamental
theorem of calculus gives
\begin{equation}\label{eq:diagonal}
  R(y)_{kk}-1=2\int_\gamma C_{\gamma(t)}\big(e_k,e_k,\dot\gamma(t)\big)\,dt .
\end{equation}
In this notation, \cite[Prop.~4]{PS} expresses $\rho_{kk}$ as the ratio of the second partial
derivatives of $f^2$ at the current portfolio and at the pure portfolio, i.e.\
$\rho_{kk}=R(x)_{kk}/R(e_k)_{kk}$, and \cite[Prop.~5]{PS} reads
$\big(F(e_k)^2-G_y(e_k)^2\big)/F(e_k)^2=1-R(y)_{kk}$.

\begin{remark}[Economic interpretation]
$R(y)_{kk}$ is the squared stand-alone capital of line $k$ predicted by the square-root formula
calibrated at $y$. By \eqref{eq:diagonal} its deviation from one is the Cartan tensor
integrated from the pure portfolio to the calibration portfolio, and so signals
non-ellipticity between the two.
\end{remark}

\subsection{The size of the Cartan tensor}
We use $\|C_\xi\|=\sup_{|w|=1}|C_\xi(w,w,w)|$.

\begin{proposition}\label{prop:cartannorm}
\begin{enumerate}[label=\textup{(\roman*)}]
\item $\displaystyle\|C_\xi\|=\sup_{|u|=|v|=|w|=1}|C_\xi(u,v,w)|=\tfrac12\sup_{|w|=1}\|D_wR(\xi)\|_\op$;
  in particular $|(D_wR(\xi))v|\le2\|C_\xi\|\,|w|\,|v|$.
\item With $\Pi_\xi$ the orthogonal projection onto $\xi^\perp$,
  \[
    \|C_\xi\|=\sup_{v\perp\xi,\,|v|=1}|C_\xi(v,v,v)|=\tfrac12\sup_{v\perp\xi,\,|v|=1}
    \|\Pi_\xi D_vR(\xi)\Pi_\xi\|_\op .
  \]
\item With $\|C_\xi\|_F^2=\sum_{i,j,k}C_{ijk}^2=\tfrac14\sum_k\|\partial_kR(\xi)\|_F^2$:
  $\tfrac1n\|C_\xi\|_F\le\|C_\xi\|\le\|C_\xi\|_F$.
\end{enumerate}
\end{proposition}

\begin{proof}
(i) For symmetric multilinear forms on a real Hilbert space the supremum on the diagonal
equals the supremum over all arguments \cite{Ba}. Hence, by \eqref{eq:Cijk},
\[
  \|C_\xi\|=\sup_w\sup_{u,v}|C_\xi(u,v,w)|=\tfrac12\sup_w\|D_wR(\xi)\|_\op .
\]

(ii) Write $w=\alpha\xi+v$ with $v\perp\xi$. As $C_\xi(\xi,\cdot,\cdot)=0$, we get
$C_\xi(w,w,w)=C_\xi(v,v,v)$ with $|v|\le|w|$, and a cubic form attains its supremum on unit
vectors. The second equality follows as in (i) for the restriction of $C_\xi$ to $\xi^\perp$.

(iii) The upper bound is Cauchy--Schwarz. For the lower one,
$\|C\|_F^2=\sum_k\|C(\cdot,\cdot,e_k)\|_F^2\le\sum_kn\|C(\cdot,\cdot,e_k)\|_\op^2\le n^2\|C\|^2$.
\end{proof}

Part (iii) gives closed-form bounds that require only the partial derivatives of the
fundamental matrix; by (ii), $n$ may be replaced by $n-1$ there. The next lemma quantifies the
consistency condition of Lemma~\ref{lem:cartan}.

\begin{lemma}[Consistency]\label{lem:consistency}
If the segment $[\xi,\eta]$ lies in $V$, then
\[
  \big|\big(R(\eta)-R(\xi)\big)\xi\big|\le\sup_{\zeta\in[\xi,\eta]}\|C_\zeta\|\;|\eta-\xi|^2 .
\]
\end{lemma}

\begin{proof}
Let $v=\eta-\xi$, $\gamma(t)=\xi+tv$ and $g(t)=R(\gamma(t))\xi$. Then
$g'(t)=\big(D_vR(\gamma(t))\big)\xi=\big(D_vR(\gamma(t))\big)(\xi-\gamma(t))=-t\big(D_vR(\gamma(t))\big)v$,
by Lemma~\ref{lem:cartan}. By Proposition~\ref{prop:cartannorm}(i),
$|g'(t)|\le2t\,\|C_{\gamma(t)}\|\,|v|^2$, and integrating over $[0,1]$ gives the claim.
\end{proof}

\begin{remark}[Economic interpretation]
By Proposition~\ref{prop:cartannorm}(i), $\|C_\xi\|$ is half the maximal rate at which the
fundamental matrix changes, in spectral norm, per unit reallocation; by (ii) only genuine changes
of the mix count. Lemma~\ref{lem:consistency} says that the fundamental matrix calibrated at one
portfolio $\eta$ prices the marginal capital rates $R(\xi)\xi=F(\xi)\nabla F(\xi)$ of another
portfolio $\xi$ with an error that is only \emph{quadratic} in the distance, although the matrix
itself differs at first order. This is what makes recalibration and optimisation with the
square-root formula work so well (Section~\ref{sec:optimisation}). In practice $C$ can be
estimated from fundamental matrices calibrated at neighbouring mixes,
$D_vR(\xi)\approx\big(R(\xi+\varepsilon v)-R(\xi-\varepsilon v)\big)/(2\varepsilon)$ for
$v\perp\xi$, with Lemma~\ref{lem:cartan} as a consistency check. For Value-at-Risk we expect
third derivatives to be expressible through conditional moments of the risk drivers, analogous to
\cite{GLS}; we do not pursue this here.
\end{remark}

\begin{example}\label{ex:cartan}
In the running example $\|C_{y_0}\|\approx0.93$, and the largest value of $\|C_\xi\|$ found on the
sampled mixes $\xi/F(\xi)$ of Example~\ref{ex:running} is about $1.25$. The fundamental matrix
therefore changes noticeably with the mix, in line with the diagonal entries
$R(y_0)_{33}=R(y_0)_{44}=0.649$: by \eqref{eq:diagonal}, the integrated Cartan tensor between
the pure portfolios $e_3$, $e_4$ and the current mix accounts for the deviation $0.351$ from the
elliptical value one.
\end{example}

\section{The error of the square-root formula}\label{sec:global}

\subsection{Local error}

\begin{proposition}\label{prop:localerror}
If $[y,z]$ lies in $V$, then
$|F(z)^2-G_y(z)^2|\le\tfrac23\sup_{\xi\in[y,z]}\|C_\xi\|\,|z-y|^3$.
\end{proposition}

\begin{proof}
By Theorem~\ref{thm:approx}, $F^2-G_y^2$ is the Taylor remainder of order three, which equals
$\tfrac16D^3(F^2)(\xi)[z-y]^3=\tfrac23C_\xi(z-y,z-y,z-y)$ for some $\xi\in[y,z]$.
\end{proof}

\subsection{A third-order correction of the square-root formula}\label{sec:thirdorder}
The Cartan tensor not only bounds the error of the square-root formula; it also corrects it. For
$y,z\in V$ with $y^\T R(y)z>0$ define
\begin{equation}\label{eq:G3}
  G^{(3)}_y(z)^2\;=\;z^\T R(y)\,z\;+\;\frac23\,F(y)^2\,\frac{C_y(z,z,z)}{y^\T R(y)\,z}.
\end{equation}

\begin{theorem}\label{thm:thirdorder}
\begin{enumerate}[label=\textup{(\roman*)}]
\item $G^{(3)}_y(z)^2$ is positively homogeneous of degree two in $z$.
\item If $F\in C^4$ near $y$, then $F(z)^2-G^{(3)}_y(z)^2=O(|z-y|^4)$ as $z\to y$; in particular
  $G^{(3)}_y$ agrees with $F$ at $y$ up to third order.
\item Equivalently,
  \[
    G^{(3)}_y(z)^2=z^\T\Big(R(y)+\frac{1}{3\,\ell_y(z)}\,D_{z-y}R(y)\Big)z,
    \qquad \ell_y(z)=\frac{y^\T R(y)z}{F(y)^2}.
  \]
\end{enumerate}
\end{theorem}

\begin{proof}
(i) The numerator $C_y(z,z,z)$ is homogeneous of degree three and the denominator of degree one.

(ii) Since $D^3(F^2)=4C$ and $F^2\in C^4$, Taylor's formula and Theorem~\ref{thm:approx} give
\[
  F(z)^2=z^\T R(y)z+\tfrac23\,C_y(z-y,z-y,z-y)+O(|z-y|^4).
\]
Expanding the trilinear form and using $C_y(y,\cdot,\cdot)=0$ (Lemma~\ref{lem:cartan}), every
term containing $y$ vanishes, so $C_y(z-y,z-y,z-y)=C_y(z,z,z)$. The linear function $\ell_y$
satisfies $\ell_y(y)=1$ by Lemma~\ref{lem:identities}(iv). Hence
\[
  \tfrac23\,C_y(z,z,z)\Big(\frac{1}{\ell_y(z)}-1\Big)=O(|z-y|^3)\cdot O(|z-y|)=O(|z-y|^4),
\]
so dividing by $\ell_y(z)$, as in \eqref{eq:G3}, changes the error only at fourth order. Since
$F(y)>0$, agreement of the squares to third order implies agreement of $F$ and $G^{(3)}_y$ to
third order.

(iii) By \eqref{eq:Cijk}, $z^\T\big(D_{z-y}R(y)\big)z=2C_y(z,z,z-y)=2C_y(z,z,z)$, again
because $C_y(z,z,y)=0$.
\end{proof}

\begin{remark}[Economic interpretation]
By (iii), the corrected formula is again a square-root formula, but with the fundamental matrix
moved \emph{one third of the way} along its linear trend from the calibration portfolio towards
the new portfolio, rescaled by $\ell_y(z)$, the ratio of the Euler-priced capital of $z$ to the
capital of $y$. Updating the fundamental matrix by its full first-order change,
$R(y)+D_{z-y}R(y)$, would overshoot: it produces three times the correct third-order term. The
trend $D_wR(y)$ should be estimated locally, e.g.\ by central differences of fundamental
matrices calibrated at $y\pm\varepsilon w$. A secant through a distant target portfolio $y'$,
$D_{y'-y}R(y)\approx R(y')-R(y)$, is accurate only to first order in $|y'-y|$, and the resulting
error in $G^{(3)}$ is itself of third order; it does not make the formula third-order accurate.
The correction vanishes in the elliptical case and requires no risk calculation beyond the
calibrations. It is a natural candidate for transactions that change the portfolio by more than
a small amount, such as portfolio transfers, large reinsurance treaties or acquisitions; its
accuracy is asymptotic, however, and for large transactions it should be checked against the
error bounds below or a full calculation.
\end{remark}

\begin{example}\label{ex:thirdorder}
In the running example, move from $y_0$ along $z=y_0+t\,(-\tfrac12,0,\tfrac12,0,0)$, i.e.\ shift
stand-alone capital from line 1 to line 3; at $t=0.4$ this is the portfolio
$u=(0.65,1,1.60,1,1)$. Table~\ref{tab:thirdorder} shows the relative errors
$|F(z)^2-G(z)^2|/F(z)^2$ of the square-root formula calibrated at $y_0$ and of the corrected
formula. The former decay with the third power of the distance, the latter with the fourth power
until the accuracy of the finite-difference estimate of $C$ is reached. At $t=0.4$, a shift of
$28\%$ of a unit of stand-alone capital, the correction reduces the error from $0.70\%$ to
$0.03\%$. The local bound of Proposition~\ref{prop:localerror}, with the largest $\|C_\xi\|=1.21$
on the segment, gives $2.0\%$.
\end{example}

\begin{table}[ht]
\centering
\caption{Relative error of the square-root formula $G=G_{y_0}$ and of its third-order correction
$G^{(3)}=G^{(3)}_{y_0}$ in the running example.}\label{tab:thirdorder}
\small
\begin{tabular}{@{}rrrr@{}}
\toprule
$t$ & $|z-y_0|$ & $|F^2-G^2|/F^2$ & $|F^2-(G^{(3)})^2|/F^2$\\
\midrule
0.4 & 0.283 & $7.0\cdot10^{-3}$ & $3.2\cdot10^{-4}$\\
0.2 & 0.141 & $8.5\cdot10^{-4}$ & $8.8\cdot10^{-6}$\\
0.1 & 0.071 & $1.0\cdot10^{-4}$ & $1.3\cdot10^{-6}$\\
0.05 & 0.035 & $1.2\cdot10^{-5}$ & $2.7\cdot10^{-7}$\\
\bottomrule
\end{tabular}
\end{table}

\subsection{Global bounds on the positive orthant}

Proposition~\ref{prop:localerror} is the natural form of the error control asked for in
\cite[Sect.~2.2]{PS}, but it is local: the supremum along $[y,z]$ is not controlled a priori. We
now use positivity to make it global. \emph{For the rest of this section}, $F$ is monotone and
convex (equivalently, by positive homogeneity, subadditive), $y\in\Mp$ is fixed, and
\[
  R=R(y),\qquad G(z)=\sqrt{z^\T Rz},\qquad a=Ry=\nabla F(y).
\]
By monotonicity and subadditivity, $0\le a_k\le1$; this is \cite[Thm 4]{Pa17} for normalised
diversification functions. As $F$ and $G$ are homogeneous of degree one, relative errors depend
only on the mix and may be studied on the simplex $\Delta$; under convexity $R\ge0$, so $G$ is
real.

\subsubsection*{An envelope from the axioms}

\begin{proposition}\label{prop:envelope}
For $z\ge0$,
\[
  L(z):=\max\big(\la a,z\ra,\|z\|_\infty\big)\le F(z)\le\|z\|_1=:U(z),\qquad
  \la a,z\ra\le G(z)\le\textstyle\sum_k\sqrt{R_{kk}}\,z_k .
\]
\end{proposition}

\begin{proof}
Convexity gives $F(z)\ge F(y)+\la\nabla F(y),z-y\ra=\la a,z\ra$, since $F(y)=\la\nabla F(y),y\ra$.
Monotonicity gives $F(z)\ge F(z_ke_k)=z_k$, and subadditivity $F(z)\le\sum_kz_kF(e_k)=\|z\|_1$.
For $G$, the Cauchy--Schwarz inequality for the semi-inner product of $R$ yields
$\la a,z\ra=y^\T Rz\le\sqrt{y^\T Ry}\sqrt{z^\T Rz}=G(z)$, and the triangle inequality for the
seminorm $G$ yields $G(z)\le\sum_kz_kG(e_k)$.
\end{proof}

\begin{corollary}\label{cor:ratio}
On the positive orthant, $F/G\le1/\min_ka_k$ and
$G/F\le\max_k\sqrt{R_{kk}}\cdot\min\big(n,1/\min_ka_k\big)$.
\end{corollary}

\begin{proof}
On $\Delta$, $F\le1$, $G\ge\min_ka_k$, $G\le\max_k\sqrt{R_{kk}}$ and $F\ge\max(\min_ka_k,1/n)$;
homogeneity extends the bounds.
\end{proof}

We call $\tilde G=\min(\max(G,L),U)$ the \emph{clipped square-root formula}.

\begin{proposition}\label{prop:clipped}
\begin{enumerate}[label=\textup{(\roman*)}]
\item $\tilde G$ is positively homogeneous of degree one.
\item If $\|y\|_\infty<1<\|y\|_1$, then $\tilde G=G$ near $y$; in particular $\tilde G$ agrees
  with $F$ at $y$ to second order.
\item For all $z\ge0$, $\max(F,\tilde G)/\min(F,\tilde G)\le\sup_\Delta U/L\le
  \min\big(n,1/\min_ka_k\big)$.
\end{enumerate}
\end{proposition}

\begin{proof}
(i) is clear. (ii) $G\ge\la a,z\ra$ everywhere, and $\|y\|_\infty<1=G(y)<\|y\|_1=U(y)$; by
continuity $\|z\|_\infty<G(z)<U(z)$ near $y$. (iii) Both $F$ and $\tilde G$ take values in
$[L,U]$, and on $\Delta$ we have $U=1$ and $L\ge\max(\min_ka_k,1/n)$.
\end{proof}

\begin{remark}[Economic interpretation]
Diversified capital lies between the larger of Euler-priced capital and the capital of the
largest single line, and the undiversified capital. The calibrated square-root formula respects
the lower Euler bound automatically, but not necessarily the other two: it does not know the
axioms. Clipping costs nothing locally and keeps the formula within these bounds however far the
portfolio moves from the calibration point. It does not make the clipped formula itself monotone
or subadditive, but it guarantees the worst-case ratio (iii). We do not expect the envelope to be
improvable on the basis of local data alone, since $F$ can be modified far from $y$ within the
envelope without changing its second-order behaviour at $y$; we have not proved a formal
sharpness result. Quantitative global bounds require global information on non-ellipticity,
which the Cartan tensor provides.
\end{remark}

\subsubsection*{A bound in terms of the Cartan tensor}

\begin{theorem}\label{thm:global}
Let $\Cb=\sup_{\Mp}\|C\|<\infty$. For every $z\in V$, with $\hat z=z/F(z)$,
\[
  \Big|1-\frac{G(z)^2}{F(z)^2}\Big|\le\tfrac23\,n\,\Cb\,|\hat z-y|^3\le\tfrac23\,n^{5/2}\Cb ,
\]
and the same bound holds for $|G(z)/F(z)-1|$.
\end{theorem}

\begin{proof}
By homogeneity of degree two of $F^2$ and $G^2$ we may assume $z=\hat z\in\M$, and by
continuity it suffices to treat $\hat z\in\Mp$. The segment $[y,\hat z]$ then lies in the open
orthant. Both endpoints satisfy $\|\xi\|_1\ge1$ by Proposition~\ref{prop:box}, and as this
condition is linear on the orthant, it holds on the whole segment. By monotonicity,
\[
  F(\xi)\ge\|\xi\|_\infty\ge\tfrac1n\|\xi\|_1\ge\tfrac1n\qquad(\xi\in[y,\hat z]).
\]
Since $C$ is homogeneous of degree $-1$ (Lemma~\ref{lem:cartan}) and $\xi/F(\xi)\in\Mp$,
we get $\|C_\xi\|=\|C_{\xi/F(\xi)}\|/F(\xi)\le n\Cb$, and Proposition~\ref{prop:localerror} now gives
$|1-G(\hat z)^2|\le\tfrac23n\Cb|\hat z-y|^3$. Finally $y,\hat z\in(0,1]^n$ by
Proposition~\ref{prop:box}, so $|\hat z-y|\le\sqrt n$. The bound for $G/F$ follows from
$|1-t|\le|1-t^2|$ for $t\ge0$.
\end{proof}

\begin{remark}[Economic interpretation]
The relative error of the square-root formula grows \emph{cubically} in the distance between
the mix of the portfolio and the calibration mix, does not depend on the size of the
portfolio, and vanishes in the elliptical case. The factor $n$ has a concrete origin: without
hedges, the straight line between two unit-capital portfolios sags towards the origin at most
down to capital $1/n$, since its largest line keeps at least this much capital. By
Proposition~\ref{prop:cartannorm}, $\Cb$ is half the maximal speed at which the fundamental
matrix changes; the theorem converts this speed into a uniform error bound over all mixes.
Positivity enters twice: it keeps $\Mp$ in the unit cube, which bounds distances, and it keeps
segments between unit-capital portfolios away from the origin, which bounds $C$ along them.
\end{remark}

\begin{remark}[Value-at-Risk]\label{rem:VaR}
Without subadditivity let $s=\max_\Delta F$. Then $\|z\|_1\ge1/s$ on $\Mp$, and the proof of
Theorem~\ref{thm:global} goes through with $n$ replaced by $ns$. If $R$ is indefinite, $G^2$ may
be negative; on the orthant this is excluded if $R$ is copositive. The envelope of
Proposition~\ref{prop:envelope} is no longer available, since it uses convexity.
\end{remark}

\begin{example}\label{ex:global}
In the running example the minimal marginal capital rate is $\min_ka_k=0.153$ and
$\|y_0\|_\infty=0.577<1<2.157=\|y_0\|_1$, so Proposition~\ref{prop:clipped}(ii) applies, but the
global factor $\min(5,1/0.153)=5$ is valid and uninformative; it is driven by the independent
lines~3 and~4 with small marginal capital rates. With $\Cb\approx1.25$, the largest value found
on the sampled mixes, Theorem~\ref{thm:global} would give $\tfrac23\cdot5\cdot1.25\cdot0.283^3
=9.4\%$ for the portfolio of Example~\ref{ex:thirdorder} at $t=0.4$, against the local bound of
$2.0\%$ and the actual error of $0.70\%$. Both statements rest on the numerical convexity and
monotonicity of Example~\ref{ex:running} and on an estimate of $\Cb$ over a region, not over all
of $\Mp$; they illustrate the orders of magnitude rather than prove a bound for Value-at-Risk.
\end{example}

\section{RORAC-optimal portfolios and the stability of portfolio optimisation}\label{sec:optimisation}

The fundamental matrix also connects the geometry of the manifold of constant risk with
portfolio optimisation in the sense of Markowitz. Let $\mu\in\R^n$ be the vector of expected
P\&L in excess of the risk-free return, measured per unit of stand-alone capital, i.e.\ in the
coordinates $y$. For a portfolio $y\in V$ the \emph{return on risk-adjusted capital} is
\[
  \mathrm{RORAC}(y)=\frac{\la\mu,y\ra}{F(y)} .
\]
If $F$ is the standard deviation, this is the Sharpe ratio. Since $\mathrm{RORAC}$ is homogeneous
of degree zero, maximising it is the same as maximising $\la\mu,y\ra$ on the manifold of constant
risk $\M$. If capital is computed from uncentred P\&L, it already nets the expected profit; to
avoid counting expected returns twice, RORAC is then usually based on the capital for unexpected
loss, i.e.\ on centred $X$, as in the running example.

\subsection{The optimality condition}

\begin{proposition}\label{prop:rorac}
Let $y^*$ be an interior point of $V$ with $F(y^*)=1$ and $s^*=\la\mu,y^*\ra>0$.
\begin{enumerate}[label=\textup{(\roman*)}]
\item If $y^*$ maximises the RORAC, then
  \begin{equation}\label{eq:foc}
    R(y^*)\,y^*=\frac{\mu}{s^*},
  \end{equation}
  i.e.\ the unit normal of $\M$ at $y^*$ is $\mu/|\mu|$, and every line has the same marginal
  RORAC: $\mu_k/\partial_kF(y^*)=s^*$ for all $k$ with $\partial_kF(y^*)\ne0$.
\item Conversely, if $F$ is convex and \eqref{eq:foc} holds, then $y^*$ maximises the RORAC on
  $V$, and the maximal RORAC is $s^*$.
\end{enumerate}
\end{proposition}

\begin{proof}
(i) The Lagrange condition for maximising $\la\mu,y\ra$ subject to $F(y)=1$ is
$\mu=\lambda\nabla F(y^*)$. Pairing with $y^*$ and using $\la\nabla F(y^*),y^*\ra=1$ gives
$\lambda=s^*$, and $\nabla F(y^*)=R(y^*)y^*$ by Proposition~\ref{prop:firstorder}.
(ii) For convex, positively homogeneous $F$ the supporting hyperplane inequality gives
$\la\nabla F(y^*),z\ra\le F(z)$ for all $z\in V$. Hence
$\la\mu,z\ra=s^*\la\nabla F(y^*),z\ra\le s^*F(z)$, i.e.\ $\mathrm{RORAC}(z)\le s^*$.
\end{proof}

\begin{corollary}\label{cor:tangency}
In the elliptical case of Theorem~\ref{thm:elliptical}, assume $P^{-1}\mu\in\operatorname{int}V$.
Then the RORAC-optimal portfolio is $y^*\propto P^{-1}\mu$ with maximal RORAC
$s^*=\sqrt{\mu^\T P^{-1}\mu}$; in units of money (Proposition~\ref{prop:coordinates}) it is
proportional to $\Sigma_{\tilde X}^{-1}\mu_Q$, where $\Sigma_{\tilde X}$ is the covariance matrix of
the P\&L per unit of money and $\mu_Q$ the vector of expected excess returns. This is the
tangency portfolio of Markowitz and Sharpe.
\end{corollary}

\begin{proof}
With $R\equiv P$, \eqref{eq:foc} reads $Py^*=\mu/s^*$, and $F$ is convex, so
Proposition~\ref{prop:rorac}(ii) applies. In units of money,
$R_Q\equiv c_\varrho^2\Sigma_{\tilde X}$ by Proposition~\ref{prop:coordinates}, and the constant
$c_\varrho^2$ only rescales the portfolio.
\end{proof}

\begin{remark}[Economic interpretation]
Condition \eqref{eq:foc} is the familiar statement that a portfolio is RORAC-optimal when all
lines earn the same return on their marginal capital \cite{Ta99}. Geometrically, the optimal
portfolio is the point of the manifold of constant risk at which the vector of expected excess
returns is normal to it: any capital-neutral reallocation from there leaves expected return
unchanged to first order. The fundamental matrix at the optimum plays the role of the
correlation matrix in Markowitz' tangency portfolio. In particular, the square-root formula
calibrated at $y^*$ has the same optimum as the true risk function, since both have the same
gradient there.
\end{remark}

\subsection{Sensitivity to estimation errors}

The optimal portfolio depends on two estimated inputs: the expected excess returns $\mu$ and
the fundamental matrix. We consider an error $\delta\in\R^n$ in $\mu$ and an error $E\in\R^{n\times n}$, a symmetric
matrix, in the fundamental matrix, so that the optimum is computed from $\mu+\delta$ and
$R(\cdot)+E$. Let $W\in\R^{n\times(n-1)}$ have orthonormal columns spanning $T_{y^*}\M$, and
let $\Rt=W^\T R(y^*)W$ be the fundamental matrix restricted to capital-neutral reallocations.

\begin{theorem}\label{thm:sensitivity}
In the setting of Proposition~\ref{prop:rorac}, assume that $\Rt$ is positive definite. Then, to
first order in $\delta$ and $E$, the optimal unit-capital portfolio changes by
\begin{equation}\label{eq:dy}
  \Delta y^*=\frac{1}{s^*}\,W\,\Rt^{-1}\,W^\T\big(\delta-s^*E\,y^*\big),
\end{equation}
and in particular
\[
  |\Delta y^*|\le\frac{|W^\T(\delta-s^*Ey^*)|}{s^*\,\lambda_{\min}(\Rt)} .
\]
If the matrix $R(y^*)+E$ is used as a constant matrix in the square-root formula, the maximal
RORAC perceived by the optimiser changes by $\la y^*,\delta\ra-\tfrac{s^*}{2}\,y^{*\T}Ey^*$.
\end{theorem}

\begin{proof}
By Proposition~\ref{prop:rorac}(i), applied to the perturbed inputs, the perturbed optimum
$y$ with $F(y)=1$ and its maximal RORAC $s$ satisfy
\[
  s\,\big(R(y)+E\big)\,y=\mu+\delta .
\]
Since $\delta$ and $E$ are small, we make the ansatz
\[
  y=y^*+\Delta y,\qquad s=s^*+\Delta s,
\]
with $\Delta y$ and $\Delta s$ of first order in $\delta$ and $E$. We insert this into the
optimality condition, expand $R(y^*+\Delta y)=R(y^*)+D_{\Delta y}R(y^*)+O(|\Delta y|^2)$, and
keep only terms of first order, i.e.\ we drop all products of two of the small quantities
$\Delta y$, $\Delta s$, $\delta$, $E$. The terms of order zero cancel, since $s^*R(y^*)y^*=\mu$
by \eqref{eq:foc}, and we obtain
\[
  s^*R(y^*)\Delta y+s^*\big(D_{\Delta y}R(y^*)\big)y^*+s^*Ey^*+\Delta s\,R(y^*)y^*=\delta .
\]
By Lemma~\ref{lem:cartan}, $\big(D_{\Delta y}R(y^*)\big)y^*=0$, so the derivative of $R$ does
not contribute, and
\[
  s^*R(y^*)\Delta y+s^*Ey^*+\Delta s\,R(y^*)y^*=\delta .
\]
The constraint $F(y)=1$ gives $\la\nabla F(y^*),\Delta y\ra=y^{*\T}R(y^*)\Delta y=0$, so
$\Delta y\in T_{y^*}\M$, say $\Delta y=W\beta$. Multiplying by $W^\T$ and using
$W^\T R(y^*)y^*=0$ gives $s^*\Rt\beta=W^\T(\delta-s^*Ey^*)$, which is \eqref{eq:dy}. For the
perceived RORAC with the constant matrix $\hat R=R(y^*)+E$, the maximum of
$\la\mu+\delta,z\ra/\sqrt{z^\T\hat Rz}$ is $\big((\mu+\delta)^\T\hat R^{-1}(\mu+\delta)\big)^{1/2}$;
differentiating its square at $\delta=0$, $E=0$ and using $R(y^*)^{-1}\mu=s^*y^*$ gives
$2s^*\la y^*,\delta\ra-s^{*2}y^{*\T}Ey^*$, and dividing by $2s^*$ gives the claim.
\end{proof}

\begin{remark}[Economic interpretation]\label{rem:stability}
Theorem~\ref{thm:sensitivity} identifies three sources of instability of portfolio
optimisation.
\begin{enumerate}[label=\textup{(\alph*)},leftmargin=2em]
\item \emph{Flat directions.} Errors are amplified by $\Rt^{-1}$, i.e.\ by the inverse
  curvature of the manifold of constant risk (Proposition~\ref{prop:secondorder}). If the
  manifold is almost flat in some capital-neutral direction, so that reallocating along it hardly
  changes capital at second order, small errors produce large shifts of the optimum along that
  direction. This is a geometric form of the well-known instability of Markowitz optimisation
  \cite{Mic,BG}; in the elliptical case $\Rt$ is the correlation matrix restricted to
  capital-neutral reallocations, and the amplification is governed by its smallest eigenvalue,
  in line with \cite{PP}.
\item \emph{Low attainable RORAC.} The amplification is inversely proportional to $s^*$: the less
  attractive the best portfolio, the less well determined it is.
\item \emph{Only relative errors in marginal rates matter.} Errors in expected returns enter as
  $\delta/s^*$ and errors in the fundamental matrix through $Ey^*$, the error of the estimated
  marginal capital rates at the optimum. Since $\mu=s^*R(y^*)y^*$, a relative error of a given
  size in $\mu$ and a relative error of the same size in $R(y^*)$ have effects of the same order:
  structurally, neither input is more critical than the other. The empirical finding of
  \cite{CZ} that errors in means are far more harmful than errors in variances and covariances
  thus reflects the much larger estimation error of means, not the structure of the problem.
  Moreover, $W^\T$ annihilates every component of $\delta$ and of $Ey^*$ proportional to
  $\mu$: a common relative error in all expected returns, or an error in the fundamental matrix
  that changes all marginal rates proportionally, does not move the optimum. What matters is the
  error in \emph{relative} marginal returns and \emph{relative} marginal capital rates. Errors in
  the curvature part $\Rt$ of the fundamental matrix affect the optimum only at second order,
  through the amplification factor; they become critical if they make the estimate of $\Rt$
  indefinite. For convex risk measures, estimated fundamental matrices should therefore be
  checked, and if necessary corrected, to be positive semi-definite on capital-neutral
  reallocations.
\end{enumerate}
If $\Rt$ is indefinite at a point satisfying \eqref{eq:foc}, as can happen for Value-at-Risk,
the point is a saddle of the RORAC on $\M$ rather than a maximum, and the optimum may jump when
the inputs change slightly.
\end{remark}

\begin{example}\label{ex:rorac}
In the running example we assume illustrative expected margins
$\mu_U=(0.10,\,0.10,\,0.05,\,0.05,\,0.08)$ per current position, i.e.\ $\mu_k=\mu_{U,k}/x_k$ in
stand-alone units. The current
portfolio earns a RORAC of $0.38/8.115=4.68\%$. The optimum, computed with the iteration of
Theorem~\ref{thm:iteration} below, earns $s^*=5.09\%$; at the same capital it holds
$u^*=(0.70,\,0.70,\,1.66,\,1.66,\,1.34)$, i.e.\ less of the twin lines~1 and~2, which share the
common shock, and more of the independent lines~3 and~4. The distance of the mixes is
$|y_0-y^*|=0.413$. The smallest eigenvalue of $\Rt$ is $0.596$, so errors in relative marginal
returns are amplified by up to $1/(s^*\lambda_{\min}(\Rt))\approx33$.
\end{example}

\subsection{The cost of a mis-calibrated correlation matrix}

Theorem~\ref{thm:sensitivity} also prices the use of a wrong matrix. Suppose a company steers
its portfolio with a square-root formula whose matrix $\hat R=R(y^*)+E$ differs from the
fundamental matrix at the optimum, and possibly with erroneous expected returns $\mu+\delta$. It
then chooses $\hat y\propto\hat R^{-1}(\mu+\delta)$, the optimum of Markowitz optimisation with
these inputs.

\begin{corollary}\label{cor:miscal}
In the setting of Theorem~\ref{thm:sensitivity}, let $\hat R$ be invertible with
$\hat y\in V$, and put $g=W^\T(\delta-s^*Ey^*)$ and $\epsilon=|\delta|/s^*+|Ey^*|$. Then the true
RORAC of $\hat y$ falls short of the optimum by
\[
  s^*-\mathrm{RORAC}(\hat y)=\frac{1}{2s^*}\,g^\T\Rt^{-1}g+O\big(\epsilon^2(\epsilon+|E|)\big).
\]
In particular, for correct expected returns ($\delta=0$) the loss is
$\tfrac{s^*}{2}\,(W^\T Ey^*)^\T\Rt^{-1}(W^\T Ey^*)+O(|E|\,|Ey^*|^2)$. If $\hat R=R(y_0)$ is the
fundamental matrix at another portfolio $y_0$ with $F(y_0)=1$ and $[y_0,y^*]\subseteq V$, then
$|Ey^*|\le\sup_{[y_0,y^*]}\|C\|\,|y_0-y^*|^2$ by Lemma~\ref{lem:consistency}, and the loss is
$O(|y_0-y^*|^4)$.
\end{corollary}

\begin{proof}
Write $R=R(y^*)$. Since $\mu=s^*Ry^*$,
\[
  \hat R^{-1}(\mu+\delta)=s^*(I+R^{-1}E)^{-1}\big(y^*+R^{-1}\delta/s^*\big)
  =s^*\big(y^*+R^{-1}(\delta/s^*-Ey^*)\big)+O\big(s^*|E|\epsilon\big),
\]
by the Neumann series, because the first-order terms are $R^{-1}\delta/s^*$ and
$-R^{-1}Ey^*$, and all higher terms contain a factor $R^{-1}E$ applied to a vector of size
$O(\epsilon)$. Decompose $R^{-1}(\delta/s^*-Ey^*)=\alpha y^*+v$ with $v\in T_{y^*}\M$. Then
$\alpha=O(\epsilon)$, and up to the positive factor $s^*(1+\alpha)$ and an error
$O(\epsilon(\epsilon+|E|))$, $\hat y$ is $y^*+v$. Testing $Rv=R(R^{-1}(\delta/s^*-Ey^*))-\alpha
Ry^*$ against $t\in T_{y^*}\M$ gives $t^\T Rv=\la t,\delta/s^*-Ey^*\ra$, so $v=W\beta$ with
$\Rt\beta=g/s^*$, and $v^\T Rv=s^{*-2}g^\T\Rt^{-1}g$.

RORAC is homogeneous of degree zero, and every $z$ with $\la\nabla F(y^*),z\ra>0$ is a positive
multiple of $y^*+w_T$ with $w_T=z/\la\nabla F(y^*),z\ra-y^*\in T_{y^*}\M$. For $z=\hat y$ this gives
$w_T=v+O(\epsilon(\epsilon+|E|))$. For tangential $w_T$ we have $\la\mu,y^*+w_T\ra=s^*$, since
$\mu=s^*\nabla F(y^*)$, and $F(y^*+w_T)=1+\tfrac12w_T^\T Rw_T+O(|w_T|^3)$ by
\eqref{eq:secondordercapital}. Hence
\[
  s^*-\mathrm{RORAC}(\hat y)=\tfrac{s^*}{2}\,w_T^\T Rw_T+O(|w_T|^3)
  =\tfrac{s^*}{2}\,v^\T Rv+O\big(\epsilon^2(\epsilon+|E|)\big),
\]
which is the formula. For $\delta=0$, $\epsilon=|Ey^*|\le|E||y^*|$. The last statement follows
from Lemma~\ref{lem:consistency} with $\xi=y^*$, $\eta=y_0$, and $|E|=O(|y_0-y^*|)$.
\end{proof}

\begin{remark}[Economic interpretation]
The economic cost of a wrong correlation matrix is the RORAC forgone by steering with it, and
Corollary~\ref{cor:miscal} shows that it depends on the error only through $W^\T Ey^*$, the error
in the relative marginal capital rates at the optimum. Whether the matrix reproduces the total
capital is secondary. This gives an economic price to the central observation of \cite{PS}: a
traditional calibration matches capital but distorts sensitivities, so $W^\T Ey^*\ne0$ and the
loss is of the order of the squared sensitivity error. The sensitivity-implied calibration
matches the sensitivities at the calibration portfolio; calibrated at the current portfolio, it
loses only RORAC of fourth order in the distance to the optimum. Since $\Rt^{-1}$ enters,
mis-calibration is most expensive in directions in which the manifold of constant risk is nearly
flat.

For an insurer with an internal model, the formula indicates the steering loss caused by using
the correlation matrix of a regulatory standard formula, a figure that could be reported in the
ORSA. The comparison is only indicative, however: the standard-formula matrix acts on the
stand-alone capital requirements of the standard formula, which are themselves computed by
standard-formula rules and differ from those of the internal model. A full comparison has to use
the standard-formula risk function in the same exposures, as in \cite{Ai25}, where the residual
between the two is represented by scenarios (Remark~\ref{rem:scenarios}).
\end{remark}

\begin{example}\label{ex:miscal}
In the running example, Table~\ref{tab:miscal} shows the relative RORAC loss of one step of
Markowitz optimisation, $\hat y\propto\hat R^{-1}\mu$, with four matrices: the fundamental matrix
at the current portfolio, the Pearson correlation matrix of the model \cite[eq.~(32)]{PS}, the
tail-correlation matrix implied by pairwise benchmark portfolios in \cite{PS}, and the identity.
The ranking of the losses follows the size of the tangential error $|W^\T Ey^*|$, not that of
$|Ey^*|$: the benchmark-implied matrix has a large error in the marginal capital rates, but almost
entirely in the direction of $\mu$, which does not move the optimum. For the Pearson and the
benchmark-implied matrices the second-order formula of Corollary~\ref{cor:miscal} is accurate. For
the fundamental matrix at the current portfolio it underestimates the loss by a factor of about
two: with $|y_0-y^*|=0.413$ the optimum is too far away for the asymptotic regime, although
$|Ey^*|=0.086$ is well within the bound $1.25\cdot0.413^2=0.21$ of Lemma~\ref{lem:consistency}.
The benchmark-implied matrix, a coincidence of this example, does better than one step with the
fundamental matrix; one recalibration (Theorem~\ref{thm:iteration}) reduces the loss of the
latter to $10^{-7}$.
\end{example}

\begin{table}[ht]
\centering
\caption{Relative RORAC loss $1-\mathrm{RORAC}(\hat y)/s^*$ of one Markowitz step with the matrix
$\hat R$ in the running example, and its second-order prediction by
Corollary~\ref{cor:miscal}.}\label{tab:miscal}
\small
\begin{tabular}{@{}lrrrr@{}}
\toprule
Matrix $\hat R$ & $|Ey^*|$ & $|W^\T Ey^*|$ & loss & predicted\\
\midrule
Fundamental matrix at current portfolio & 0.086 & 0.086 & 0.59\% & 0.26\%\\
Pearson correlation matrix & 0.466 & 0.136 & 1.51\% & 1.44\%\\
Benchmark-implied (pairwise) & 0.395 & 0.044 & 0.077\% & 0.088\%\\
Identity & 0.303 & 0.298 & 5.28\% & 3.39\%\\
\bottomrule
\end{tabular}
\end{table}

\subsection{Markowitz optimisation with recalibrated fundamental matrices}

In practice one would compute the optimum with the square-root formula, i.e.\ by Markowitz
optimisation with the fundamental matrix calibrated at the current portfolio $y_0$, and then
recalibrate. This leads to the iteration
\begin{equation}\label{eq:iteration}
  y_{k+1}=\Phi(y_k)=R(y_k)^{-1}\mu ,\qquad k=0,1,2,\dots
\end{equation}
No normalisation is needed, since $R$ is homogeneous of degree zero, so that $\Phi(\lambda y)=
\Phi(y)$.

\begin{theorem}\label{thm:iteration}
Let $y^*$ be RORAC-optimal with $F(y^*)=1$ and $s^*>0$, so that \eqref{eq:foc} holds. Then
$s^*y^*$ is a fixed point of $\Phi$, and for every $y\in\M$ with $R(y)$ invertible and
$[y,y^*]\subseteq V$,
\[
  \big|s^{*-1}\Phi(y)-y^*\big|\le\|R(y)^{-1}\|_\op\,\sup_{\xi\in[y,y^*]}\|C_\xi\|\;|y-y^*|^2 .
\]
Consequently, if $\|R^{-1}\|_\op$ and $\|C\|$ are bounded near $y^*$, the normalised iterates of
\eqref{eq:iteration} converge quadratically to $y^*$ for all starting points with mix close
enough to $y^*$. The capital of the limit $s^*y^*$ is the maximal RORAC, $F(s^*y^*)=s^*$.
\end{theorem}

\begin{proof}
By \eqref{eq:foc}, $\mu=s^*R(y^*)y^*$, so $\Phi(y^*)=s^*y^*$, and $\Phi(s^*y^*)=\Phi(y^*)$ by
homogeneity. For $y\in\M$,
\[
  s^{*-1}\Phi(y)-y^*=R(y)^{-1}\big(R(y^*)-R(y)\big)y^* ,
\]
and Lemma~\ref{lem:consistency} with $\xi=y^*$, $\eta=y$ bounds
$|(R(y)-R(y^*))y^*|$ by $\sup_{[y,y^*]}\|C\|\,|y-y^*|^2$. Normalising $s^{*-1}\Phi(y)$ to
$\M$ changes the distance to $y^*$ only by a bounded factor, which gives quadratic convergence.
Finally $F(s^*y^*)=s^*F(y^*)=s^*$.
\end{proof}

\begin{remark}[Economic interpretation]
The first step of \eqref{eq:iteration} is classical Markowitz optimisation, with the
fundamental matrix at the current portfolio in place of a covariance or correlation matrix. By
Theorem~\ref{thm:iteration} its error is of second order in the distance between the current
and the optimal portfolio, and one or two recalibrations at the new portfolio suffice. In the
elliptical case the first step is already exact. This gives the square-root formula a sound role
in portfolio optimisation, even where it is not globally exact. Quadratic convergence rests on
the consistency of the fundamental matrix, $\big(D_vR(y)\big)y=0$, through
Lemma~\ref{lem:consistency}, and needs no more smoothness than $F\in C^3$. For an estimated
matrix field that violates the consistency condition, the fixed point is shifted as described in
Theorem~\ref{thm:sensitivity}, and the iteration converges, if at all, only linearly. The
iteration also gives the practical answer to the instability discussed above: errors in the
fundamental matrix are reduced by recalibration, whereas errors in expected returns are not.
\end{remark}

\begin{example}\label{ex:iteration}
In the running example, starting from the current portfolio, the distance of the normalised
iterates to $y^*$ falls from $0.413$ to $0.090$, $5.7\cdot10^{-4}$ and about $6\cdot10^{-7}$; the
relative RORAC loss falls from $8.0\%$ for the current portfolio to $0.59\%$, $1.0\cdot10^{-7}$ and
$3\cdot10^{-14}$. The bound of Theorem~\ref{thm:iteration}, with $\|R(y_0)^{-1}\|_\op=1.64$ and
$\Cb\approx1.25$, gives $0.35$ for the first step and $0.017$ for the second.
\end{example}

\section{Concluding remarks}\label{sec:conclusion}

The fundamental matrix extends the sensitivity-implied tail-correlation matrix of \cite{PS}
from the current portfolio to all portfolios. It determines the geometry of the manifold of
constant risk, its signature decides convexity, it equals the correlation matrix in the
elliptical case, and its rate of change, the Cartan tensor, controls the error of the
square-root formula, globally on the positive orthant for monotone and convex risk functions.
Factorised, it is a small set of deterministic scenarios that reproduce capital and its
sensitivities, which makes the dependence structure of an internal model communicable. In
portfolio optimisation, the curvature of the manifold of constant risk governs how sensitive the
optimum is to estimation errors, and recalibrating the fundamental matrix removes the error of
the square-root formula at quadratic speed.

The Finsler point of view also suggests a measure for the risk of a \emph{reallocation}
rather than of a portfolio. If $F$ were defined, positive and convex for long and short positions,
it would be a Minkowski norm, and for a path $\gamma$ of portfolios from $A$ to $B$ the Finsler
length $\int_0^1F(\dot\gamma(t))\,dt$ would add up the capital of the infinitesimal trades, each
assessed on its own. By positive homogeneity and convexity,
$\int_0^1F(\dot\gamma)\,dt\ge F\big(\int_0^1\dot\gamma\,dt\big)=F(B-A)$, so direct rebalancing
along the straight line is a shortest path. This is the analogue of the flatness result for the
pure covariance metric in \cite[Prop.~1]{LM}; whether the Finsler length is a meaningful price of
rebalancing remains to be seen.

Three questions seem most relevant for applications. How can the fundamental matrix be
estimated efficiently as a function of the portfolio mix, together with its rate of change, the
Cartan tensor? At which portfolio should a regulator calibrate a fixed correlation matrix, and
for which range of portfolios does the resulting formula remain reliable? And which of the
results carry over to risk functions that are not smooth, such as Value-at-Risk for discrete
P\&L distributions or the standard formula with its case distinctions?

\begin{table}[ht]
\centering
\caption{Dictionary (stand-alone units, $y\in\M$, $R=R(y)$).}\label{tab:dictionary}
\small
\renewcommand{\arraystretch}{1.12}
\begin{tabularx}{\textwidth}{@{}p{3.4cm}p{3.3cm}X@{}}
\toprule
Geometry & Formula & Economic meaning\\
\midrule
Manifold of constant risk & $F(y)=1$ & portfolios requiring one unit of capital\\
Coordinates $y_k$ & $u_kx_k$ & exposure in units of stand-alone capital\\
$\|y\|_1$ & $\sum_ky_k$ & undiversified capital\\
Fundamental matrix & $\tfrac12H_{F^2}(y)$ & dependence structure valid near $y$; sensitivity-implied tail-correlation matrix at $y=x$\\
Homogeneity & $R(\lambda y)=R(y)$ & depends on the mix, not the size\\
Gradient, normal & $Ry$, $Ry/|Ry|$ & marginal capital rates\\
Tangent space & $y^\T Rv=0$ & capital-neutral reallocations\\
Support function & $h=1/|Ry|$ & reciprocal length of the marginal-capital vector\\
Second fundamental form & $h\,v^\T Rv$ & second-order capital cost of a reallocation\\
Rank-one factorisation & $R=\sum_is_i\cdot s_i^\T$ & deterministic scenarios; $s_1$ Euler scenario, others change of diversification\\
Signature & $(+1)\oplus\sig\II$ & convexity; negative directions: concentration saves capital\\
Gauss--Kronecker curv. & $\det R\cdot h^{n+1}$ & sign: $\det R$; size: generalised variance vs.\ marginal capital\\
Monotonicity & $Ry\ge0$ & no line acts as a hedge\\
Antichain & no $y<z$ on $\Mp$ & no unit-capital portfolio dominates another\\
Elliptical case & $R\equiv P$ & correlation matrix, for every risk measure (centred P\&L)\\
Cartan tensor & $\tfrac12\partial_kR_{ij}$ & rate of change of $R$ with the mix\\
$\|C\|$ & $\tfrac12\sup_w\|D_wR\|_\op$ & maximal speed of change of $R$\\
Consistency & $(R(\eta)-R(\xi))\xi=O(|\eta-\xi|^2)$ & nearby matrices price marginal capital to second order\\
Diagonal $R_{kk}$ & & predicted squared stand-alone capital\\
Envelope & $L\le F\le U$ & Euler/largest line $\le$ diversified $\le$ undiversified capital\\
Global error & $\tfrac23n\Cb|\hat z-y|^3$ & cubic in the change of mix\\
Third-order correction & $R+\frac{1}{3\ell}D_{z-y}R$ & move $R$ one third along its trend\\
Normal $\parallel\mu$ & $R(y^*)y^*=\mu/s^*$ & RORAC-optimal portfolio; equal marginal RORAC\\
Inverse curvature & $\Rt^{-1}$ & amplification of estimation errors in optimisation\\
Tangential error & $W^\T Ey^*$ & error in relative marginal capital rates; determines the RORAC loss of a wrong matrix\\
\bottomrule
\end{tabularx}
\end{table}

\subsection*{Acknowledgements}
Parts of the derivations, the numerical computations and the drafting of this manuscript were
carried out with the assistance of Claude (Anthropic), an AI system. The authors have reviewed
the results and take full responsibility for the content of the paper.

\end{document}